\documentclass[12pt,reqno,a4paper]{amsart}
\usepackage[T1,OT1]{fontenc}
\usepackage{mathtools,amssymb,needspace}
\usepackage{mathptmx}
\usepackage[protrusion=false]{microtype}
\makeatletter
\def\hyper@nopatch@bib{}
\makeatother
\usepackage[unicode,hidelinks]{hyperref}
\IfFileExists{orcidlink.sty}{\usepackage{orcidlink}}{}
\ifdefined\orcidlink\else
  \usepackage{xcolor}
  \DeclareRobustCommand{\orcidlink}[1]{%
    \href{https://orcid.org/#1}{%
      \begingroup
      \setlength{\unitlength}{1pt}%
      \begin{picture}(7,7)
        \put(3.5,3.5){\color[HTML]{A6CE39}\circle*{7}}%
        \put(0,0){\makebox(7,7){\color{white}\sffamily\bfseries
          \fontsize{5}{5}\selectfont iD}}%
      \end{picture}%
      \endgroup}}%
\fi
\usepackage{bookmark}
\makeatletter
\@ifundefined{subjclassname@2020}{%
  \@namedef{subjclassname@2020}{\textup{2020} Mathematics Subject Classification}%
}{}
\makeatother

\allowdisplaybreaks[1]
\numberwithin{equation}{section}
\theoremstyle{plain}
\newtheorem{theorem}{Theorem}[section]
\newtheorem{proposition}[theorem]{Proposition}
\newtheorem{lemma}[theorem]{Lemma}

\newcounter{proofserial}
\newcounter{proofstep}[proofserial]
\ifdefined\AddToHook
  \AddToHook{env/proof/begin}{\stepcounter{proofserial}}
\else
  \usepackage{etoolbox}
  \AtBeginEnvironment{proof}{\stepcounter{proofserial}}
\fi

\makeatletter
\newcommand{\stepinproof}[1]{%
  \if@inlabel\leavevmode\else\par\indent\fi
  \refstepcounter{proofstep}%
  \textit{Step~\theproofstep.\enspace #1.}\enspace\ignorespaces}
\makeatother

\DeclareRobustCommand{\gKdVname}{gKdV}
\DeclareRobustCommand{\authorid}[1]{\texorpdfstring{\textsuperscript{\orcidlink{#1}}}{}}
\newcommand{\authoremail}[1]{%
  \href{mailto:#1}{{\fontencoding{T1}\ttfamily\detokenize{#1}}}}
\newcommand{\R}{\mathbb R}
\newcommand{\kk}{\kappa}
\newcommand{\T}{\mathbb T}
\newcommand{\ave}[1]{\left\langle #1\right\rangle}
\newcommand{\Dc}{\mathcal D}
\newcommand{\Dx}{D_x}
\newcommand{\Res}{\mathcal R}
\newcommand{\cur}{\mathcal C}
\newcommand{\mav}{\mathcal M}
\newcommand{\prox}{\mathcal E}
\newcommand{\real}{\operatorname{Re}}
\newcommand{\imag}{\operatorname{Im}}
\newcommand{\sgn}{\operatorname{sgn}}
\newcommand{\La}{\Lambda}
\newcommand{\cB}{\mathcal B}
\newcommand{\cU}{\mathcal U}

\hypersetup{pdfstartview={},bookmarksdepth=3,
  pdftitle={Failure of strong soliton resolution for the focusing mass-critical gKdV equation},
  pdfauthor={Fan Xu, Bo Yang, Lei Zhang},
  pdfsubject={Oscillatory profiles and soliton resolution for the focusing mass-critical gKdV equation}}

\title[Failure of strong soliton resolution]{Failure of strong soliton resolution
for the focusing mass-critical \gKdVname\ equation}
\author[Fan Xu]{Fan Xu\authorid{0009-0003-2040-5339}}
\author[Bo Yang]{Bo Yang\authorid{0009-0000-1561-883X}}
\author[Lei Zhang]{Lei Zhang\authorid{0000-0003-1514-3795}}
\address{School of Mathematics and Statistics,
Hubei Key Laboratory of Engineering Modeling and Scientific Computing,
Huazhong University of Science and Technology,
Wuhan 430074, Hubei, P.R. China}
\email{\authoremail{2026510746@hust.edu.cn},
\authoremail{boyang_0717@hust.edu.cn},
\authoremail{lei_zhang@hust.edu.cn}}
\date{December 26, 2026}
\subjclass[2020]{Primary 35Q53, 35B40. Secondary 35B33, 35Q55}
\keywords{Generalized Korteweg--de Vries equation, soliton resolution,
mass-critical equation, wave packets, modified energy}

\begin{document}

\begin{abstract}
We consider the focusing mass-critical generalized Korteweg--de Vries
equation $u_t+\partial_x(u_{xx}+u^5)=0$ on the line and show that
strong $L^2$ soliton resolution can fail along every sequence of
times tending to infinity. Writing $Q$ for the ground state, we
construct real-valued, mean-zero Schwartz data $u_0$ of mass
$\sqrt{6/5}\,M(Q)$ for which the solution exists for all $t\ge0$
and remains uniformly bounded in $H^1$. For this solution, the
limit inferior of the $L^2$ error in any approximation by a fixed
free Airy wave and finitely many fixed $L^2$ profiles is at least
$\|u_0\|_2$, even when the scales and centers of the profiles vary
arbitrarily with time. The construction begins with a left-moving
wave packet whose expansion rate is determined by the second-order
mass constraint through the interaction of the third and fifth
harmonics with the first. We then use a modified energy estimate
uniform in the terminal time to construct an exact solution
asymptotic to this packet. The sharp lower bound follows from the
concentration of the Fourier mass in shrinking neighborhoods of
$\pm1$ as the width of the packet grows like $t^{1/3}$.
\end{abstract}

\maketitle

\section{Introduction}

We consider the Cauchy problem for the focusing mass-critical
generalized Korteweg--de Vries (gKdV) equation on the line,
\begin{equation}\label{p:main}
 u_t+\partial_x(u_{xx}+u^5)=0,\quad u(t_0)=u_0\in L^2(\R;\R).
\end{equation}
For real-valued $H^1$ solutions, the mass and energy
\[
 M(u(t))=\int_{\R}u(t,x)^2\,dx,\quad
 E(u(t))=\frac12\int_{\R}u_x(t,x)^2\,dx
          -\frac16\int_{\R}u(t,x)^6\,dx
\]
are conserved \cite{KPV,KKSV}. The scaling and translation
symmetries of \eqref{p:main} preserve the mass and act on
solutions by $u(t)\mapsto T_{\lambda,z}u(\lambda^{-3}t)$, where
for $\lambda>0$ and $z\in\R$ we set
\[
 T_{\lambda,z}f(x)=\frac{1}{\sqrt{\lambda}}\,
 f\left(\frac{x-z}{\lambda}\right).
\]
We denote the positive even ground state by $Q$ and its mass
by $q$, so that
\[
 Q''+Q^5=Q,\quad Q(y)=\frac{3^{\frac14}}{\sqrt{\cosh(2y)}},
 \quad q:=M(Q)=\frac{\pi\sqrt3}{2}.
\]
With $Q_{\lambda,z}=T_{\lambda,z}Q$, the solitary waves
$\pm Q_{\lambda,z+t/\lambda^2}$ travel to the right at
speed $\lambda^{-2}$, whereas free Airy waves have group velocity
$-3\xi^2$ at frequency $\xi$.

In his 2006 thesis, C{\^o}te~\cite[p.~26]{CoteThese2006}
suggested that every global solution of gKdV should resolve into
a sum of solitons and a linear term. He also asked whether
$\|u(t)\|_\infty\to0$ as $t\to\infty$ implies linear scattering.
In his seminar paper~\cite[p.~III--16]{CoteSeminaire2006},
he repeated this question and asked about resolution in the
critical and supercritical cases, referring to the remainder
as a dispersive term.

To distinguish dispersion from linear scattering, we consider
a strong $L^2$ version of the soliton resolution conjecture for
\eqref{p:main}. In this formulation, every forward global solution
uniformly bounded in $H^1(\R)$ would admit a decomposition
\begin{equation}\label{p:sr}
 u(t)=\sum_{j=1}^J\sigma_j Q_{\lambda_j(t),z_j(t)}
          +e^{-t\partial_x^3}u_++o_{L^2}(1),\quad t\to+\infty,
\end{equation}
where $J\ge0$ is finite, $\sigma_j\in\{-1,1\}$ and
$u_+\in L^2(\R)$ is fixed. In view of the flattening solitary
waves of Martel and Pilod~\cite{MPflat}, we allow the scales and
centers to vary freely, without prescribing limiting velocities
or imposing asymptotic separation.

The following theorem rules out \eqref{p:sr} even along
subsequences and gives a negative answer to C{\^o}te's
scattering question.

\begin{theorem}[Failure of strong soliton resolution]\label{p:fail}
There exist real mean-zero Schwartz data of mass
$q_{\rm osc}=\sqrt{6/5}\,q$ for which the solution $u$ of \eqref{p:main}
exists for all $t\ge0$, remains uniformly bounded in $H^1(\R)$
and obeys $\|u(t)\|_\infty=O(t^{-1/6})$ as $t\to\infty$.
For every integer $J\ge0$, all fixed $u_+,f_1,\ldots,f_J\in L^2(\R)$
and arbitrary scales $\lambda_j(t)>0$ and centers $z_j(t)\in\R$,
this solution satisfies
\begin{equation}\label{p:lower}
 \liminf_{t\to\infty}
 \left\|u(t)-e^{-t\partial_x^3}u_+
 -\sum_{j=1}^J T_{\lambda_j(t),z_j(t)}f_j\right\|_2
 \ge\sqrt{q_{\rm osc}}.
\end{equation}
In particular, \eqref{p:sr} fails along \emph{every} sequence
$t_n\to\infty$, even if the profiles and the Airy datum are
chosen after the sequence is specified and then kept fixed
along it.
\end{theorem}

With $J=0$, \eqref{p:lower} precludes scattering despite the
uniform decay of $u$, and equality holds for $u_+=0$ by
conservation of mass. In descriptions of gKdV dynamics in terms
of solitons and radiation \cite{BDKM1995,FriedmanEtAl2023}, the
distinction is essential, since $u$ itself qualifies as radiation
if one requires only decay in $L^\infty$. The example does not address versions of the conjecture
that concern generic data \cite{CoteFriederich2023,Friederich,LinaresPonce2023}
or allow exceptions \cite{MunozSurvey}.

For the focusing energy-critical wave equation in dimensions
$3,4,5$, Duyckaerts~et~al.~\cite[Conjecture~5.5]{DKM} asked
whether every forward global solution bounded in the energy space
resolves along every sequence $t_n\to\infty$ into the same
traveling waves, up to translation and scaling, together with
the same free wave. Duyckaerts~et~al.~\cite[Theorem~1.1]{DJKM}
proved resolution along some sequence, while Chen~et~al.%
~\cite{CHS3,CHS5} disproved the assertion for fixed profiles in
dimensions three and five. In their examples, incoming radiation
drives the core along the conformal orbit of a sign-changing
stationary state. After subtraction of the free wave, every
sequence still admits a subsequence along which the solution
converges strongly in the energy space to a stationary state
that may depend on the subsequence. Theorem~\ref{p:fail} excludes
even such a subsequential decomposition for the gKdV solution
constructed here.

For the mass-critical gKdV equation, Kenig~et~al.~\cite{KPV} proved
scattering for small $L^2$ data, with finer asymptotics for
small localized data obtained in \cite{HN,Segata}. Below the
ground-state mass, Dodson and Gavrus~\cite{DG} proved that
solutions initially close to the soliton in $L^2$ must leave
its neighborhood. At mass $q$, the soliton satisfies
\eqref{p:sr} with $J=1$ and $u_+=0$, while the solution of
Martel~et~al.~\cite{MMR2} blows up in finite time.

Above the ground-state mass, \eqref{p:sr} is known for several
classes of solutions. For $H^1$ data near $Q$ with sufficient
decay on the right, the classification of
Martel~et~al.~\cite{MMR1} builds on the rigidity theorem of
Martel and Merle~\cite{MM}. In the soliton regime of this
classification, the solution resolves into a solitary wave and
a free Airy wave with a remainder tending to zero in $H^1$
\cite[Theorem~1.1 and Remark~1.2]{MMNR}.
Examples with several solitons include pure multi-solitons
of distinct speeds \cite{MartelN},
solutions with prescribed radiation \cite{CoteMix} and three
solitons with a common limiting speed and logarithmic separation
\cite{LY3}.

For slowly decaying data near $Q$,
Martel~et~al.~\cite{MMR3} exhibited solutions with unbounded
$H^1$ norm, while Martel and Pilod~\cite{MPflat} constructed
flattening solitary waves of width comparable to $t^\nu$ for
any $0<\nu<1/3$. Rescaling these solitary waves to unit width
recovers $Q$ locally in $L^2$, whereas the same rescaling
in our construction produces oscillations of unbounded frequency.

Indeed, the solution in Theorem~\ref{p:fail} is a left-moving
wave packet with the asymptotic form
\[
 u(t,x)=2\kk\sqrt{a(t)}\,Q\bigl(a(t)(x-X(t))\bigr)
       \cos(x+\phi(t))+O_{L^2}(a(t)),
\]
where $\kk=(3/10)^{1/4}$, $a(t)\sim(9ct)^{-1/3}$ with
$c=\sqrt{17}/(15\pi)$, and $X(t)=-3t+O(t^{1/3})$ as
$t\to\infty$. As the width of the envelope grows like $t^{1/3}$,
the carrier frequencies $\pm1$ become $\pm a(t)^{-1}$ in the
rescaled variable $y=a(t)(x-X(t))$.

The choice of envelope reflects the connection between gKdV and
the quintic nonlinear Schr\"odinger equation (NLS) developed
by Tao~\cite{Tao} and Killip~et~al.~\cite{KKSV}. In the
normalization of \cite[Theorem~4.1]{KKSV},
$\Phi=2\kk Q$ generates an NLS standing wave of mass
$2q_{\rm osc}$, the threshold for the scattering result of
Dodson~\cite{DodsonNLS} (see also \cite[Theorem~2.7]{DG}).
Since all rescalings of $Q$ have the same mass, the leading
envelope equation leaves the expansion rate undetermined.
At second order, the third and fifth harmonics
feed back into the equation for the first harmonic, and the
mass constraint then selects the expansion rate.

We then construct an approximate packet $W$ whose residual
decays faster than any power of $t^{-1}$. To obtain an exact
solution, we prescribe $W(T)$ as terminal data for \eqref{p:main}
and estimate the error backward in time uniformly in $T$.
Since the linearized potential $5W^4$ is of order $a^2$, a direct
energy estimate incurs a factor $\exp(CT^{1/3})$ that cannot
be absorbed by any power of $T^{-1}$. A Fourier correction to the quadratic form,
together with separate estimates for the three tangent components
and the pairing of the error with $W$, reduces the growth
coefficient to $O(a^3)=O(t^{-1})$, so that the decay of the residual
offsets the resulting polynomial loss.

The concentration of Fourier mass near $\pm1$ is related to
the Airy--Strichartz inequality \cite{FS} and to the frequency
modulations in the Airy profile decomposition \cite{KKSV,ShaoAiry}.
In the intervals of radius $\sqrt{a(t)}$ about $\pm1$, every
fixed profile has vanishing Fourier mass uniformly in its scale
and center. The same holds for every free Airy wave, while the
packet retains all its mass there in the limit, yielding \eqref{p:lower}.

\textbf{Organization of the paper.}\enspace
In Section~\ref{p:formal}, we construct the approximate wave
packet $W$ and determine its expansion rate from the mass
constraint at second order. In Section~\ref{p:back}, we prove
a backward estimate for $u_T-W$ under the terminal condition
$u_T(T)=W(T)$, with constants independent of $T$. Finally, in
Section~\ref{p:limit}, we construct an exact solution by a
compactness argument and use the concentration of its Fourier
mass to complete the proof of Theorem~\ref{p:fail}.

\section{Construction of the approximate packet}\label{p:formal}

We normalize the carrier frequencies to $\pm1$ and write
$a(t)$, $X(t)$ and $\phi(t)$ for the reciprocal width, center
and phase of the packet, respectively. Its amplitude, expansion
rate and mass are governed by the constants
\begin{equation}\label{p:constants}
 \kk=\left(\frac{3}{10}\right)^{\frac14},\quad
 c=\frac{\sqrt{17}}{15\pi},\quad
 q_{\rm osc}=2\kk^2q=\sqrt{\frac65}\,q.
\end{equation}

The leading envelope satisfies the stationary quintic NLS
equation, which leaves the expansion rate undetermined because
all rescalings of $Q$ have the same mass. To recover this rate,
we expand the packet in odd harmonics and use mass and energy
conservation to solve for the first harmonic at successive
orders. Its first correction is purely imaginary, so the mass
can first change at order $a^2$, when the third and fifth
harmonics begin to affect the amplitude. Requiring this change
to vanish gives a quadratic equation whose positive root is $c$
in \eqref{p:constants}.

We use the real $L^2$ pairing and the unitary Fourier transform
with the conventions
\[
 (f,g)=\real\int_{\R} f(x)\overline{g(x)}\,dx,\quad
 \widehat f(\xi)=\frac{1}{\sqrt{2\pi}}
      \int_{\R}e^{-ix\xi}f(x)\,dx .
\]

For the expansion in the slow variable $y\in\R$ and the angular
variable $\theta$ on the circle $\T$ of length $2\pi$, we set
\[
 \ave{F}=\frac1{2\pi}\int_\R\int_0^{2\pi}F(y,\theta)\,d\theta\,dy,
 \quad
 \La=\tfrac12+y\partial_y,\quad
 \Dc=\partial_\theta+a\partial_y .
\]
We seek a real profile $P=P(a,y,\theta)$ containing only odd
Fourier modes in $\theta$ and use the notation
\[
 P_k(a,y)=\frac{1}{2\pi}\int_0^{2\pi}
               P(a,y,\theta)e^{-ik\theta}\,d\theta,\quad
 F(a)=\sum_{n\ge0}a^n[F]_n
\]
for angular Fourier coefficients and formal power series,
respectively. We require each $[P]_n$ to be a trigonometric
polynomial in $\theta$ with Schwartz coefficients in $y$ and
define the corresponding packet in physical space by
\begin{equation}\label{p:profile}
 W=W(a,X,\phi)(x)=\sqrt a\,P(a,y,\theta),
 \quad y=a(x-X),\quad \theta=x+\phi .
\end{equation}
To describe the evolution of the width and the correction to
the group velocity, we introduce two functions $b$ and $v$
through the system
\begin{equation}\label{p:vel}
 \frac{\dot a}{a}=-3a^2 b(a),\quad
 \dot X=-3+3a v(a),\quad \dot\phi=1-3a^2 .
\end{equation}
Writing $\partial_t^0$ for differentiation along \eqref{p:vel}
at fixed $x$, we have $\partial_t^0 y=-3a^2by-a\dot X$. Since
$\partial_x$ acts on $P$ as $\Dc$, the residual takes the form
\begin{align}
 \prox&=\partial_t^0 W+\partial_x(W_{xx}+W^5)
             =3a^{\frac52}\Res(a,y,\theta),\label{p:error}\\
 \Res&=\frac{\partial_\theta(1+\partial_\theta^2)}{3a^2}P
       +\frac{1+\partial_\theta^2}{a}P_y
       -b(\La+a\partial_a)P-vP_y-P_\theta\notag\\
 &\hspace{16mm}
       +\partial_\theta(P_{yy}+\tfrac13P^5)
       +\tfrac a3\partial_y(P_{yy}+P^5).\label{p:R}
\end{align}
Treating $a,y,\theta$ as independent variables in \eqref{p:R}
allows us to construct a single family for which the residual
and the errors in the conserved quantities vanish to every order
as $a\downarrow0$. To measure the decay in $y$ and sum over
angular frequencies, we use the seminorms
\[
 p_{d,\ell,m}(G)=\sum_{k\in\mathbb Z}(1+|k|)^d
 \sum_{h=0}^m\|(1+|y|)^\ell\partial_y^h G_k\|_\infty,
 \quad d,\ell,m\in\mathbb N_0,
\]
where $G_k$ denotes the $k$th Fourier coefficient of $G$ in $\theta$.

\Needspace{6\baselineskip}
\begin{proposition}\label{p:approx}
There exist $P$, $b$ and $v$, smooth up to $a=0$, with $P$
smooth in $\theta$ and Schwartz in $y$, such that
\begin{align}
 P&=\kk Q(y)(e^{i\theta}+e^{-i\theta})+O(a),&
 P_k&=O(a^2)\quad(|k|\ne1),\label{p:leadingP}\\
 b&=ca+O(a^2),& v&=a+O(a^2),\notag
\end{align}
and for every integer $K\ge5$ there is $a_K>0$ such that
for all $0<a\le a_K$ and $X,\phi\in\R$,
\begin{equation}\label{p:apbounds}
 \|\prox\|_{H^2}+
 |M(W)-q_{\rm osc}|+|2E(W)-q_{\rm osc}|\le a^K .
\end{equation}
The angular sum defining $P$ is locally finite for $a>0$,
and $P$ is smooth up to $a=0$ in every seminorm $p_{d,\ell,m}$.
In these seminorms the expansion \eqref{p:leadingP} holds and
the residual satisfies, for all fixed $d,\ell,m,r,L\in\mathbb N_0$,
\[
 p_{d,\ell,m}(\partial_a^r\Res)=O(a^L)\quad\text{as }a\downarrow0.
\]
\end{proposition}

We prove Proposition~\ref{p:approx}, the main result of this
section, in Section~\ref{p:series} by constructing the expansion
to all orders and realizing the resulting formal series as a
smooth family. To prepare for the induction, we derive the
solvability conditions for the first harmonic in
Section~\ref{p:solvability} and determine the leading coefficients
of $b$ and $v$ in Section~\ref{p:expansion}.

\subsection{Solvability identities}\label{p:solvability}
To identify the solvability conditions for the formal equation
$\Res=0$, we expand the first harmonic and the coefficients of
\eqref{p:vel} as
\[
 P_1=\kk F,\quad F=Q+\sum_{j\ge1}a^j(A_j+iB_j),\quad
 (b,v)=\sum_{j\ge1}a^j(b_j,v_j)
\]
with real coefficients and impose $P_{-k}=\overline{P_k}$ and
$P_k=O(a^2)$ for $|k|\ge3$. On these higher modes the leading
multiplier $ik(1-k^2)/3$ is invertible, and the term
of order $a^{-1}$ in \eqref{p:R} is diagonal in $k$. Thus
$[\Res_k]_n=0$ determines $[P_k]_{n+2}$ once the first harmonic
is known through order $n$. Since $[\Res_1]_n$ involves the
higher harmonics only through order $n$, we can solve for the
first harmonic before advancing the higher modes.

The normalization $10\kk^4/3=1$ reduces the leading
equation for the first harmonic to $Q''-Q+Q^5=0$. At each
subsequent order $n\ge1$, linearization about this ground
state gives
\begin{equation}\label{p:hom}
 \kk^{-1}[\Res_1]_n=L_-B_n-iL_+ A_n-b_n\La Q-v_n Q'+H_n ,
\end{equation}
where $H_n$ is known from earlier orders and
\begin{equation}\label{p:L}
 L_-=-\partial_y^2+1-Q^4,\quad L_+=-\partial_y^2+1-5Q^4 .
\end{equation}
The kernels of $L_-$ and $L_+$ are spanned by $Q$ and $Q'$,
respectively, since these functions solve the homogeneous
equations and the Wronskian of two $L^2$ solutions vanishes
at infinity. Both potentials act compactly from $H^2$ to $L^2$,
so the Fredholm alternative gives solvability on the kernel
complements. For Schwartz data, elliptic regularity and the
exponential decay of the potential imply that its product
with the solution is Schwartz. Moving this product to the
right and convolving with $e^{-|y|}/2$ then shows that
the solution itself is Schwartz. We fix the remaining multiples
of $Q'$ and $Q$ by imposing
\begin{equation}\label{p:gauge}
 (A_n,Q')=0,\quad B_n(0)=0 .
\end{equation}
The solvability conditions reduce to $(\real H_n,Q)=0$ and
$(\imag H_n,Q')=0$, since $(Q,\La Q)=(Q,Q')=0$ makes both
independent of $b_n$ and $v_n$ at order $n$. We therefore
verify them using constraints on the lower-order coefficients,
leaving the determination of $b_n,v_n$ to the next order.

To derive these constraints from mass and energy, we set
\begin{equation}\label{p:averages}
 \mav=\frac{1}{2\kk^2}\ave{P^2},\quad
 \cur=\frac{1}{2\kk^2}\ave{(\Dc P)^2-\tfrac{a^2}3P^6-P^2},\quad
 S=-\Dc^2P-a^2P^5-P .
\end{equation}
The angular averages of $M(W)$ and $2E(W)-M(W)$ are
$2\kk^2\mav$ and $2\kk^2\cur$, respectively. Since the first
variation of $\cur$ in a direction $G$ at fixed $a$ is
$\kk^{-2}\ave{SG}$, we pair the residual with $P$ and $S$
to obtain
\begin{equation}\label{p:formalcons}
 \ave{P\Res}=-\kk^2 ab\,\mav'(a),\quad
 \ave{S\Res}=-\kk^2 ab\,\cur'(a).
\end{equation}
Indeed, apart from the dilation term, \eqref{p:R} is a linear
combination of $P_\theta$, $P_y$ and $\Dc(\Dc^2P+a^2P^5)$
with coefficients depending only on $a$. Integration by parts
shows that each of these terms is orthogonal to both $P$ and
$S$, while for the dilation term the skew symmetry of $\La$
and the commutator $[\Dc,\La]=a\partial_y$ give
\[
 \ave{S\La P}=a\ave{(\Dc P)P_y}-\tfrac{a^2}{3}\ave{P^6},
 \quad
 \ave{S(\La+a\partial_a)P}=\kk^2 a\,\cur'(a).
\]
Here the first identity accounts for the explicit $a$-dependence
of $\cur$ in \eqref{p:averages}, completing the derivation
of \eqref{p:formalcons}.

To apply these identities at order $n$, suppose that
$[\Res]_\ell=0$ for $\ell<n$ and that
\begin{equation}\label{p:compat}
 [\mav]_\ell=0\ \ (1\le\ell<n),\quad
 [\cur]_\ell=0\ \ (1\le\ell\le n).
\end{equation}
Since $[S]_0=0$, the first variation of the second average
shows that $[\cur]_n$ is independent of $[P]_n$, so we can
verify \eqref{p:compat} before solving at order $n$. In view
of $ab=O(a^2)$, these constraints force the right-hand sides
of \eqref{p:formalcons} to vanish at orders $n$ and $n+1$,
respectively. On the left, the identity
$[S]_1=-2\partial_{\theta y}[P]_0$ reduces the corresponding
coefficients to
\[
 2\kk(\real[\Res_1]_n,Q),\quad
 -4\kk(\imag[\Res_1]_n,Q') ,
\]
respectively. Their vanishing gives the two solvability
conditions in \eqref{p:hom} for arbitrary $b_n,v_n$. Although
the second pairing is taken one order higher, it involves
no coefficient of $\Res$ beyond order $n$, since the only
possible contribution of $[\Res]_{n+1}$ is paired with
$[S]_0=0$.

\subsection{The coefficient that determines the expansion}\label{p:expansion}
The first nontrivial constraints arise at order two, where
$[\cur]_2=0$ determines $v_1$ and $[\mav]_2=0$ determines $b_1^2$.
The first-order phase correction suffices to compute $[\cur]_2$,
whereas $[\mav]_2$ also involves the second-order correction
$A_2$ to the amplitude.

Since the third and fifth harmonics enter the equation for $A_2$,
we begin by computing their leading terms. The coefficients of
$(e^{i\theta}+e^{-i\theta})^5$ at frequencies $3$ and $5$ are
$5$ and $1$, respectively, so the equations for the higher
harmonics at order zero give
\[
 [P_3]_2=\kk\,\frac3{16}Q^5,\quad
 [P_5]_2=\kk\,\frac1{80}Q^5,\quad [P_k]_2=0\quad(k\ge7).
\]
Turning to the first harmonic at order one, we find that
$A_1=0$ and that $R=B_1$ satisfies
\[
 L_-R=b_1\La Q+v_1Q'-\tfrac13Q'''-(Q^5)' .
\]
To solve this equation, we combine the identities
\[
 L_-\left(-\frac{y^2Q}{4}\right)=\La Q,\quad
 L_-(yQ)=-2Q',\quad L_-Q'=4Q^4Q',
\]
with $Q'''=Q'-(Q^5)'$ and the normalization $R(0)=0$ to obtain
\begin{equation}\label{p:R1}
 R=-\frac{b_1}{4}y^2Q-\frac12\left(v_1-\frac13\right)yQ-\frac56Q'.
\end{equation}
The first correction to $F$ is purely imaginary, so
$[\mav]_1=[\cur]_1=0$ and we must examine the terms of order
two. Combining the cross term $2a\imag(\overline F F')$ in
$|iF+aF'|^2$, where $F'=\partial_y F$, with the constant
coefficient $20$ of $(e^{i\theta}+e^{-i\theta})^6$ gives
\begin{equation}\label{p:C2}
 [\cur]_2=-4(R,Q')+\int_{\R} Q'(y)^2\,dy
                 -\int_{\R}Q(y)^6\,dy=q(1-v_1),
\end{equation}
where we have used the two ground-state identities
\[
 \int_{\R} Q'(y)^2\,dy=\frac q2,\quad
 \int_{\R} Q(y)^6\,dy=\frac{3q}{2}.
\]
These identities follow by testing the equation for $Q$
against $Q$ and $yQ'$. By \eqref{p:C2}, the condition
$[\cur]_2=0$ is equivalent to $v_1=1$, which ensures
\eqref{p:compat} for $n=2$.

To determine $b_1^2$ from the mass constraint, we now need the
component of $A_2$ along $Q$. Substituting $v_1=1$ into the
imaginary part of the first harmonic equation at order two gives
\begin{equation}\label{p:R2}
 L_+ A_2=-b_1(\La+1)R-R'+2Q^3 R^2
                +\tfrac13R'''+(Q^4R)'+\tfrac{19}{40}Q^9 .
\end{equation}
To compute the coefficient of $Q^9$, note that the modes
$\pm1$ alone contribute $|F|^4F$ to the first harmonic of
$P^5/(3\kk)$. Since the higher harmonics first appear at
order two, each remaining contribution at this order contains
exactly one higher harmonic. Summing over its five possible
positions gives the coefficient
\[
 \frac{5\kk^4}{3}\left((4+1)\frac3{16}+\frac1{80}\right)
 =\frac{19}{40}
\]
from the modes $3$, $-3$ and $5$, respectively, with four,
one and one admissible choices of the remaining signs.

The mass correction $2(Q,A_2)+\|R\|_2^2$ takes the simpler
form $2(Q,G)$ if we write $R=fQ$ and set $G=A_2+f^2Q/2$.
Writing $\beta=b_1$ and recalling that $v_1=1$, we divide
\eqref{p:R1} by $Q$ and differentiate to obtain
\begin{equation}\label{p:f}
 f=-\tfrac{\beta}4 y^2-\tfrac13 y-\tfrac56\frac{Q'}{Q},\quad
 f'=-\tfrac{\beta}2 y-\tfrac13+\tfrac59 Q^4.
\end{equation}
To derive an equation for this corrected amplitude, we first
apply $L_+$ to the term added to $A_2$, obtaining
\[
 L_+\left(\frac12 f^2Q\right)=-2f^2Q^5-((f')^2+ff'')Q-2ff'Q' .
\]
On adding this identity to \eqref{p:R2}, we find that the terms
\[
 f\left(L_-(fQ)-\beta\La Q-Q'+\tfrac13Q'''+(Q^5)'\right)
           +f'(-Q+Q''+Q^5)
\]
vanish by the equations for $R$ and $Q$, leaving
\begin{equation}\label{p:G}
 L_+G=\left(-\beta(f+yf')-(f')^2+\tfrac13f'''\right)Q
                      +f''Q'+\tfrac{19}{40}Q^9 .
\end{equation}
To express the right-hand side in powers of the ground state,
we differentiate \eqref{p:f} and use
$(Q')^2=Q^2-Q^6/3$ to find
\[
 f''=-\tfrac\beta2+\tfrac{20}9 Q^3Q',\quad
 f'''=\tfrac{80}9 Q^4-\tfrac{40}9 Q^8 .
\]
Substituting these expressions into \eqref{p:G} and collecting
like powers of $Q$, we arrive at
\begin{equation}\label{p:Gsimple}
 L_+G=
 \left(\tfrac{\beta^2}{2}y^2-\tfrac19\right)Q
 +\tfrac{50}{9}Q^5-\tfrac{6661}{3240}Q^9
 +\tfrac\beta3(yQ+Q').
\end{equation}
The odd part of the right-hand side is orthogonal to $Q'$
because $(yQ,Q')=-q/2$ and $\|Q'\|_2^2=q/2$, as
required by the solvability condition at order two.

Since $L_+\La Q=-2Q$, we can now evaluate the mass correction
$[\mav]_2=2(Q,G)$ directly by pairing \eqref{p:Gsimple}
with $\La Q$. To compute the resulting integrals, we use
the explicit formula for $Q$ to obtain
\[
 \int_{\R}e^{i\xi y}Q(y)^2\,dy
      =\frac{q}{\cosh\left(\frac{\pi\xi}{4}\right)},\quad
 \int_{\R}Q(y)^{10}\,dy=\frac{27q}{8}.
\]
The substitution $s=e^{4y}$ reduces both expressions to beta
integrals, and differentiating the first identity twice at
$\xi=0$ gives the second moment
\[
 I_2:=\int_{\R}y^2Q(y)^2\,dy=\frac{\pi^2q}{16}.
\]
Using this moment in the first pairing and integrating by
parts in all three, we obtain
\[
 (\La Q,y^2Q)=-I_2,\quad
 (\La Q,Q^5)=\frac q2,\quad
 (\La Q,Q^9)=\frac{27q}{20}.
\]
Since the odd part of the forcing makes no contribution to
the pairing, it follows that
\begin{align}
 [\mav]_2
   &=2(Q,A_2)+\|R\|_2^2=2(Q,G)=-(\La Q,L_+G)\notag\\
   &=\frac{I_2}2\beta^2
     -\left(\frac{25}{9}-\frac{6661}{2400}\right)q
     =\frac{I_2}2\beta^2-\frac{17}{7200}q .\label{p:M2}
\end{align}
We choose the positive root $\beta=c$ in \eqref{p:constants}
because $(d/dt)(a^{-1})=3ab(a)$ by \eqref{p:vel}, so
only this root gives expansion for small positive $a$.

\subsection{Induction and smooth realization of the series}\label{p:series}

\begin{proof}[Proof of Proposition~\ref{p:approx}]
\stepinproof{Determination of $v_j$ and $b_j$ by induction}
Since $v_j$ and $b_j$ enter only the real part of \eqref{p:hom},
$A_j$ is independent of them and
\[
 B_j=B_j^0+b_j U+v_j Z,\quad
 U=-\frac14y^2Q,\quad Z=-\frac12yQ,
\]
where $B_j^0$ depends only on the earlier parameters and both
increments satisfy \eqref{p:gauge}.

With $v_1=1$ and $b_1=c$, we start the induction by solving
\eqref{p:hom} at order two for arbitrary $b_2,v_2$ and computing
the higher harmonics through order four.

Suppose that the residual vanishes through order $j\ge2$ and
that $[\mav]_\ell=[\cur]_\ell=0$ for $1\le\ell\le j$.
At order $j$, the first harmonic depends on $b_j,v_j$ only
through $iB_j$, which makes no contribution to $[\mav]_j$
since $Q$ is real. As $[\cur]_j$ is independent of $[P]_j$,
both parameters remain free. For $|k|\ge3$, solving
$[\Res_k]_n=0$ for $[P_k]_{n+2}$ requires the higher harmonics
through order $n+1$ but only the first harmonic and the parameters
through order $n$. Hence the higher harmonics are independent
of $b_j,v_j$ through order $j+1$, while their coefficients at
order $j+2$ are known functions of these two parameters.

To determine $v_j$, we examine the dependence of $[\cur]_{j+1}$
on $B_j$. Angular averaging diagonalizes the quadratic part
of $\cur$, to which the first harmonic contributes
\[
 2a\int_{\R}\imag(\overline F F')\,dy
     +a^2\int_{\R}|F'|^2\,dy.
\]
Since the nonlinear term carries a factor $a^2$, the only
contribution of $B_j$ at order $j+1$ comes from the first
integral and equals $-4(B_j,Q')$ after integration by parts.
Using $(U,Q')=0$ and $(Z,Q')=q/4$, we therefore obtain
\begin{equation}\label{p:triC}
 [\cur]_{j+1}=\text{a known constant}-qv_j .
\end{equation}
Setting $[\cur]_{j+1}=0$ now fixes $v_j$ and ensures
\eqref{p:compat} for $n=j+1$, so we can solve through this
order while leaving $b_j$, $b_{j+1}$ and $v_{j+1}$ free.

With $v_j$ fixed, the mass coefficient $[\mav]_{j+1}$ is
independent of $b_{j+1},v_{j+1}$ and depends on $b_j$ only through
$2(R,B_j)+2(Q,A_{j+1})$. To compute this dependence, we
differentiate the imaginary part of the first harmonic equation
at order $j+1$ with respect to $b_j$ and obtain
\begin{align}
 L_+\,\partial_{b_j} A_{j+1}
  ={}&-(\La+1)R-c(\La+j)U-U'
       +4Q^3RU\notag\\*
     &+\tfrac13 U'''+(Q^4U)' .\label{p:inc}
\end{align}
The first two terms arise from the action of $b_j$ on the
first-order profile and of $b_1$ on the order-$j$ profile,
while the term $4Q^3RU$ comes from the quadratic contribution
to the first harmonic. Products of the variation with higher
harmonics have order at least $j+2$, and the inequality
$2j>j+1$ rules out quadratic dependence on $b_j$.

Since $\partial_\beta R=U$, we recover the right-hand side
of \eqref{p:inc} by differentiating that of \eqref{p:R2} at
$\beta=c$ and adding $-c(j-1)U$. We can thus read off the
mass variation by differentiating \eqref{p:M2} and using
$(\La Q,U)=I_2/4$, which gives
\begin{align}
 \partial_{b_j}[\mav]_{j+1}
   &=2(R,U)-(\La Q,L_+\partial_{b_j} A_{j+1})\notag\\
   &=cI_2+\frac{c(j-1)}4I_2=\frac{j+3}{4}cI_2>0.
 \label{p:triM}
\end{align}
The positive slope uniquely determines $b_j$ through
$[\mav]_{j+1}=0$, completing the induction. Finite products
and diagonal inversion preserve the trigonometric polynomial
structure at each order, and the resulting series satisfy
$\Res=0$, $\mav=q$ and $\cur=0$.

\stepinproof{Parity and smooth realization}
With \eqref{p:gauge} and $b_1>0$, the relations \eqref{p:hom},
\eqref{p:triC} and \eqref{p:triM} determine the formal series
uniquely. To see how this fixes their parity, observe that
the transformation
\[
 \widetilde P(a,y,\theta)=P(-a,y,-\theta),\quad
 (\widetilde b(a),\widetilde v(a))=-(b(-a),v(-a))
\]
preserves the normalization, the averaged constraints and
the first-order constants, while \eqref{p:R} gives
$\widetilde{\Res}(a,y,\theta)=-\Res(-a,y,-\theta)$. The two
series for $b$ and $v$ must therefore be odd, which yields
the sharper expansions
\begin{equation}\label{p:odd}
 b=ca+O(a^3),\quad v=a+O(a^3).
\end{equation}

To preserve this symmetry in a smooth realization of the series,
we choose an even cutoff $\chi_0\in C_c^\infty((-1,1))$ equal
to one near zero. We enumerate the seminorms $p_{d,\ell,m}$
together with the absolute values of the two scalar components
and, writing $F_n=([P]_n,b_n,v_n)$ with $b_0=v_0=0$, define
\[
 (P,b,v)=F_0+\sum_{n\ge1}\chi_0\left(\frac{a}{\delta_n}\right)a^n F_n .
\]
Since the derivative of order $r<n$ of the $n$th summand
carries a factor $O_{n,r}(\delta_n^{n-r})$, we can choose
$\delta_n\downarrow0$ so that all such derivatives are bounded
by $2^{-n}$ in the first $n$ seminorms. With this choice,
the series is locally finite for $a>0$ and smooth up to zero
in every seminorm, with the prescribed Taylor coefficients.

\stepinproof{Estimates for the residual, mass and energy}\label{p:physicalstep}%
The singular terms in \eqref{p:R} act only on the higher modes,
whose sum $G$ satisfies $G(0)=\partial_a G(0)=0$ by
\eqref{p:leadingP}. Hence the identity
\[
 a^{-2}G(a)=\int_0^1(1-s)\partial_a^2G(sa)\,ds
\]
shows that $\Res$ extends smoothly to $a=0$ in every seminorm.
All its Taylor coefficients vanish by construction, so Taylor's
formula gives $p_{d,\ell,m}(\partial_a^r\Res)=O(a^L)$ for every
fixed $r,L$.
Returning to physical space, we obtain for every integer $m\ge0$
\[
 \partial_x^m\prox=3a^{\frac52}\Dc^m\Res(a,y,\theta),
 \quad \|\partial_x^m\prox\|_2\lesssim_{m,L}a^{L+2},
\]
where the change of variables from $x$ to $y$ costs $a^{-1/2}$
in $L^2$.

It remains to compare the physical integrals $M(W)$ and
$2E(W)-M(W)$ with their constant angular terms $2\kk^2\mav$
and $2\kk^2\cur$, respectively. Each nonconstant mode contributes
a multiple of
\[
 e^{ik(X+\phi)}\int_{\R}e^{\frac{iky}{a}}g_k(a,y)\,dy
 \quad(k\ne0)
\]
with $g_k$ uniformly Schwartz and the corresponding seminorms
summable over $k$. Repeated integration by parts thus bounds
the sum of these contributions by $O_L(a^L)$ for every fixed
$L$. Since both averages have constant Taylor series, we
obtain \eqref{p:apbounds} by taking $L>K$ and then decreasing
$a_K$ if necessary.
\end{proof}

\section{A backward estimate for the packet}\label{p:back}

We seek to control a perturbation of the packet $W$ backward
from a terminal time $T$. Since the potential $5W^4$ has size
$a^2$ and $a(t)\asymp t^{-1/3}$, a direct energy estimate allows
the perturbation to grow exponentially in $T^{1/3}$. To obtain
a polynomial bound in $T$, we reduce the relative growth rate
to $O(a^3)$, whose time integral grows only logarithmically.
This requires us to cancel two successive interactions with
the potential and to estimate four scalar components separately.

To identify the time and frequency scales in this estimate,
we fix a trajectory of \eqref{p:vel} for the family constructed
in Proposition~\ref{p:approx}. If $a$ is initially positive and
sufficiently small, then \eqref{p:odd} gives
\begin{equation}\label{p:mon}
 -4ca^4\le\dot a\le-2ca^4,\quad
 (a^{-3})'=9c+O(a^2).
\end{equation}
The differential inequalities give global forward existence
and $a\asymp t^{-1/3}$, so integrating the second relation
together with $\dot X=-3+O(a^2)$ yields
\begin{equation}\label{p:phase}
 a(t)\sim(9ct)^{-\frac13},\quad X(t)=-3t+O(t^{\frac13}).
\end{equation}
We write $O(a^\infty)$ for a bound $C_La^L$ valid for each fixed
$L$ at sufficiently large times, with both $C_L$ and the threshold
time independent of the terminal time.

The Fourier transform of the leading term of $W$ concentrates
on the scale $a$ about the frequencies $\pm1$. We therefore
measure a perturbation $r$ in the norm
\begin{equation}\label{p:norm}
 \|r\|_a^2=\int_{\R}\left(1+\frac{(|\xi|-1)^2}{a^2}\right)
            |\widehat r(\xi)|^2\,d\xi .
\end{equation}
For $0<a\le1$, the frequency weight controls $\|r\|_{H^1}$
uniformly and yields an additional factor of $a$ away from the
carriers. More precisely, if $\Pi$ denotes the Fourier projection
onto $\bigl\{\xi:\bigl||\xi|-1\bigr|<1/8\bigr\}$ and
$\Pi^\perp=1-\Pi$, then \eqref{p:norm} implies
\begin{equation}\label{p:proj}
 \|\Pi^\perp r\|_{H^1}\lesssim a\|r\|_a .
\end{equation}

Changes in the scale, position and phase of the packet give
rise to three distinguished directions. Differentiating
\eqref{p:profile} with respect to these parameters at fixed
$x$, we obtain the tangent vectors
\begin{equation}\label{p:tang}
 \begin{aligned}
  \mathbf T=(T_1,T_2,T_3)
   &=(a\partial_a W,-a^{-1}\partial_X W,\partial_\phi W)\\
   &=\sqrt a\,\big((\La+a\partial_a)P,P_y,P_\theta\big).
 \end{aligned}
\end{equation}
To distinguish translation of the envelope from rotation of
the phase in the moving frame, we introduce the velocities
\begin{equation}\label{p:g}
 \gamma=-\dot X=3-3a v,\quad
 \omega=\gamma-\dot\phi=\gamma-1+3a^2 .
\end{equation}
By smoothness in $a$ and the parity relations \eqref{p:odd},
these velocities satisfy
\[
 \gamma=3-3a^2+O(a^4),\quad \omega=2+O(a^4),\quad
 |\dot\gamma|+|\dot\omega|\lesssim a^5 .
\]

\subsection{The corrected quadratic form}
Our aim is to construct a quadratic form comparable to
$a^2\|r\|_a^2$ on the coercive subspace, with derivative of order
$a^5\|r\|_a^2$ along the linearized flow. We first subtract the
motion of the packet from the Airy generator so that the limiting
symbol of the remainder vanishes quadratically at the carriers.
To account for the opposite phase rotations at $\pm1$, we
choose a smooth real odd function $\psi$ satisfying
\[
 \psi(\xi)=\sgn\xi\quad\text{for }|\xi|\ge\tfrac{1}{2},
 \quad
 \frac{\psi(\xi)}{\xi}\ge2\quad\text{for }|\xi|\le\tfrac{1}{2},
\]
with $\psi(\xi)/\xi$ extended smoothly at zero.
Such a function can be obtained by interpolating between
$3\xi$ and $\sgn\xi$ on $1/4<|\xi|<1/2$ with a smooth
even cutoff. Writing $\Dx=-i\partial_x$, we set
\begin{align}
 m_a(\xi)&=\xi^2-\gamma+\omega\frac{\psi(\xi)}{\xi},
 & A&=\gamma\partial_x-i\omega\psi(\Dx),\label{p:m}\\
 V&=5W^4,\quad H=m_a(\Dx)-V,
 & L&=-\partial_x^3 . \notag
\end{align}
As a bounded symmetric perturbation of $-\partial_x^2$, the
operator $H$ is self-adjoint on $H^2(\R)$ and its quadratic
form extends to $H^1(\R)$. The operator $A$ is skew-adjoint
because $-iA$ has a real symbol, and the definition of $m_a$
yields the decomposition
\[
 L=\partial_x m_a(\Dx)+A,\quad
 \partial_x H+A=L-\partial_x(V\,\cdot\,).
\]
In the region $s=|\xi|\ge1/2$, the identity
$\gamma=\omega+1-3a^2$ yields the factorization
\begin{equation}\label{p:factor}
 m_a(\xi)=\frac{(s-1)^2(s+2)}{s}
               +3a^2+(\omega-2)\left(\frac{1}{s}-1\right).
\end{equation}
In the complementary region $s<1/2$, the lower bound on
$\psi(\xi)/\xi$ keeps $m_a$ uniformly positive.
Combining the two regions with the estimates on the velocities
gives, for some fixed $d_0,d_1>0$ and all sufficiently small $a$,
\begin{equation}\label{p:mbd}
 \begin{gathered}
 d_0\big((|\xi|-1)^2+a^2\big)\le m_a(\xi)
  \le d_1\big((|\xi|-1)^2+a^2\big),\\
 \|\partial_t m_a\|_\infty\lesssim a^5 .
 \end{gathered}
\end{equation}

For a smooth solution of $r_t=(\partial_x H+A)r$, the commutation
of $A$ with $m_a(\Dx)$ and the identity $(Hr,\partial_x Hr)=0$
give
\[
 \frac{d}{dt}\frac{1}{2}(Hr,r)
 =\frac{1}{2}\big((\partial_t m_a(\Dx)-V_t+[A,V])r,r\big),
 \quad [B,C]=BC-CB .
\]
While \eqref{p:mbd} controls $\partial_t m_a$ at the required
order, the leading part of $-V_t+[A,V]$ must still be canceled.
We therefore add a correction $(\cB r,r)/2$ whose derivative
along the free flow supplies this cancellation. Differentiation
along the full linearized flow also produces a second interaction
with the potential, which requires the cancellation expressed
in \eqref{p:Bquad}.

\begin{proposition}\label{p:Blemma}
For $0<a<a_*$ with $a_*$ sufficiently small, there is a real
self-adjoint operator $\cB$ on $L^2$, depending smoothly on
$(a,X,\phi)$, such that
\begin{equation}\label{p:Bbound}
 \|\cB r\|_{H^2}\lesssim a^2\|r\|_2,\quad
 \Pi\cB\Pi=0 .
\end{equation}
Along \eqref{p:vel} it satisfies, for real $r\in H^1$,
\begin{align}
 \left|\big((-V_t+[A,V]+\cB_t+[\cB,L])r,r\big)\right|
       &\lesssim a^5\|r\|_a^2,\label{p:Bder}\\
 |(\cB r,\partial_x(Vr))|&\lesssim a^5\|r\|_a^2 .
 \label{p:Bquad}
\end{align}
The commutator in \eqref{p:Bder} is first taken on Schwartz
functions and then extended as a quadratic form.
\end{proposition}

\begin{proof}[Proof of Proposition~\ref{p:Blemma}]
\stepinproof{Fourier estimates for the potential}
Since $P$ has only odd modes, the potential $V=5W^4$ admits
a locally finite expansion in even harmonics for $a>0$ of the form
\[
 V=\sum_{j\in2\mathbb Z} V_j,\quad
 V_j=a^2 w_j(a,a(x-X)) e^{ij(x+\phi)},\quad w_j=(5P^4)_j .
\]
With $j$ ranging over even integers, we separate the change
in $a$ from the motion of the center and phase by setting
\[
 D_j=V_{j,t}-\gamma\partial_x V_j+i\omega j V_j .
\]
The terms involving $\dot X$ and $\dot\phi$ cancel by
\eqref{p:g}, leaving the expression
\begin{equation}\label{p:Dj}
 D_j=a^2 e^{ij\theta}\frac{\dot a}{a}
                   (2+a\partial_a+y\partial_y)w_j .
\end{equation}
Rescaling the Fourier transforms of these harmonics and applying
the uniform Schwartz bounds gives, for all nonnegative integers $l,h$,
\begin{align}
 \sum_j(1+|j|)^l\int_{\R} |s-j|^h|\widehat V_j(s)|\,ds
     &\lesssim a^{2+h},\notag\\
 \sum_j(1+|j|)^l\int_{\R} |s-j|^h|\widehat D_j(s)|\,ds
     &\lesssim a^{5+h}.
 \label{p:mom}
\end{align}
The second estimate gains a factor of $a^3$ from
$\dot a/a$ in \eqref{p:Dj}, while the first estimate
with $h=3$ controls the part of the Fourier kernels away
from the harmonics, since
\[
 \sum_j(1+|j|)^l\int_{\{|s-j|>\delta\}}
       |\widehat V_j(s)|\,ds\lesssim_\delta a^5
\]
for every fixed $\delta>0$. By Young's inequality, a Fourier kernel
bounded in modulus by $F(\xi-\eta)$ has $L^2$ operator norm
at most $\|F\|_1$.

\stepinproof{Definition and bounds for the correction}
Writing $s=\xi-\eta$ for the frequency transferred by the
potential, we consider each nonzero mode $j\ne0$ separately.
Differentiation along the free flow introduces a factor
$i\Delta_j$ in the kernel of the correction, whereas the term
to be canceled carries the factor $-in_j$, where
\begin{align*}
 \Delta_j&=\eta^3-\xi^3+\gamma s-\omega j\\
   &=s\left(\gamma-3\left(\eta+\frac{s}{2}\right)^2
       -\frac{s^2}{4}\right)-\omega j,\\
 n_j&=\omega(\psi(\xi)-\psi(\eta)-j).
\end{align*}
By the tail estimate in Step~1, it suffices to divide by
$\Delta_j$ in a neighborhood of $s=j$. We therefore fix
$\delta\in(0,1/16)$, choose a smooth even cutoff $\chi$
supported in $|s|<\delta$ and equal to one for
$|s|\le\delta/2$, and define
\[
 \begin{aligned}
  b_j^*(a,\xi,\eta)&=\chi(s-j)\frac{n_j}{\Delta_j},\\
  \widehat{\cB r}(\xi)&=\frac{1}{\sqrt{2\pi}}
    \sum_{j\ne0}\int_{\R} b_j^*(a,\xi,\eta)
        \widehat V_j(\xi-\eta)\widehat r(\eta)\,d\eta .
 \end{aligned}
\]
A lower bound for the denominator follows from the positivity
of the symbol $m_a$ in the free quadratic form. Indeed, on the
support of the cutoff, $\rho=s/j\in(31/32,33/32)$
for each nonzero even $j$, whence $\psi(\rho)=1$ and
\eqref{p:m} gives
\[
 -\frac{\Delta_j}{s}
 =3\left(\eta+\frac{s}{2}\right)^2+m_a(\rho)
              +\left(\frac{j^2}{4}-1\right)\rho^2 .
\]
Since $m_a(\rho)\ge0$ by \eqref{p:mbd} and the last term controls
$j^2$ whenever $|j|\ge4$, a uniform lower bound can fail only
for $|j|=2$ near $\eta+s/2=0$. When $|j|=2$ and
$|\eta+s/2|\le1/4$, the frequencies have opposite
signs and moduli at least $23/32$, so
$\psi(\xi)-\psi(\eta)=j$ throughout a neighborhood of this set.
The numerator $n_j$ thus vanishes there for every $a$, so we
set $b_j^*=0$ in this neighborhood even at $a=0$, where
$\Delta_j$ may vanish, and outside the support of the cutoff.
On the rest of the support the preceding identity and
$|s|\asymp|j|$ give
\[
 |\Delta_j|\gtrsim |j|(1+\eta^2+j^2).
\]
The symbol $b_j^*$ therefore extends smoothly to $a=0$ and
satisfies, uniformly for $0<a<a_*$,
\begin{equation}\label{p:bsym}
 (1+\xi^2)\left(|b_j^*|+|\nabla_{\xi,\eta}b_j^*|
                   +a^{-1}|\partial_a b_j^*|\right)\lesssim 1 .
\end{equation}
To verify the derivative bounds, observe that the frequency
derivatives of $\Delta_j$ and $n_j$ are $O(1+\xi^2+\eta^2)$
and $O(1)$, respectively, while on the support of the cutoff
$n_j=O(|j|)$ and $|\partial_a\Delta_j|+|\partial_a n_j|\lesssim a|j|$.
Applying the quotient rule with the lower bound for $|\Delta_j|$
then gives \eqref{p:bsym}.

The symmetries $(j,\xi,\eta)\mapsto(-j,\eta,\xi)$ and
$(j,\xi,\eta)\mapsto(-j,-\xi,-\eta)$ of the symbol, together
with $V_{-j}=\overline{V_j}$, make $\cB$ self-adjoint and real.
The first estimate in \eqref{p:Bbound} follows by applying
Young's inequality with the symbol bound \eqref{p:bsym} and
the moment estimates \eqref{p:mom}. Locally for $a>0$, the sum
is finite, the denominator estimate bounds all parameter
derivatives of $(1+\xi^2)b_j^*$, and $\widehat V_j$ depends
smoothly on the parameters in $L^1$. Applying Young's inequality
to these derivatives gives smooth dependence in the operator
norm from $L^2$ to $H^2$.

To see why $\Pi\cB\Pi$ vanishes, observe that frequencies in
the carrier intervals with the same sign satisfy $|s-j|>\delta$
for every $j\ne0$. For opposite signs, the condition
$|s-j|\le\delta$ forces $j=\psi(\xi)-\psi(\eta)$ and hence
$n_j=0$.

\stepinproof{Cancellation in the derivative of the quadratic form}
Up to the common factor $(2\pi)^{-1/2}$, the contribution
of $V_j$ to $-V_t+[A,V]$ has kernel
\begin{equation}\label{p:uncorrected}
 -i\omega\big(\psi(\xi)-\psi(\eta)-j\big)\widehat V_j(s)
                  -\widehat D_j(s).
\end{equation}
For each $j\ne0$, the corresponding contribution to
$\cB_t+[\cB,L]$ has kernel
\begin{equation}\label{p:corrected}
 i\Delta_j b_j^*\widehat V_j(s)
   +\dot a\,(\partial_a b_j^*)\widehat V_j(s)
   + b_j^* \widehat D_j(s) .
\end{equation}
The cubic terms in $\Delta_j$ arise from the Airy symbol
$i\xi^3$, while the remaining terms follow by differentiating
the potential according to
\[
 \partial_t\widehat V_j(s)=i(\gamma s-\omega j)\widehat V_j(s)
                               +\widehat D_j(s).
\]
By \eqref{p:mon}, \eqref{p:mom} and \eqref{p:bsym}, the terms
involving $D_j$ have total operator norm $O(a^5)$, and those
involving $\dot a\,\partial_a b_j^*$ contribute at most
$O(a^4\cdot a\cdot a^2)=O(a^7)$. For $j\ne0$, the leading terms
in \eqref{p:uncorrected} and \eqref{p:corrected} cancel up to
$-i(1-\chi(s-j))n_j\widehat V_j(s)$. Since $|n_j|\lesssim1+|j|$,
the moment estimate \eqref{p:mom} with $(l,h)=(1,3)$ bounds
the sum of these remainders in operator norm by $Ca^5$.

For $j=0$ in \eqref{p:uncorrected}, the same tail estimate
reduces the analysis to $|s|<\delta/2$, where
$\psi(\xi)-\psi(\eta)$ vanishes whenever either frequency
belongs to a carrier interval. As $|\psi(\xi)-\psi(\eta)|\lesssim|s|$,
the first moment in \eqref{p:mom} bounds the remaining quadratic
form by $Ca^3\|\Pi^\perp r\|_2^2$. We thus obtain
\eqref{p:Bder} from \eqref{p:proj}, and the resulting bound
justifies extension from Schwartz functions by density.

\stepinproof{Cancellation of the second interaction}
A direct application of \eqref{p:Bbound} to the pairing in
\eqref{p:Bquad} gives only $O(a^4\|r\|_a^2)$. The additional
power of $a$ comes from the fact that evaluating the symbol
at either input carrier gives the same function of the output
frequency. This allows us to approximate $\cB r$ by $d(\Dx)(Vr)$
for a smooth real even symbol $d$ with bounded derivatives
satisfying
\[
 d(\xi)=0\quad\text{for }|\xi|\le\tfrac{3}{2},\quad
 d(\xi)=\frac{2}{|\xi|(|\xi|+1)}
                  \quad\text{for }|\xi|\ge\tfrac{5}{2}.
\]
To gain the required power in the second interaction, it
suffices to prove that
\begin{equation}\label{p:freeze}
 \|\cB r-d(\Dx)(Vr)\|_{H^1}\lesssim a^3\|r\|_a .
\end{equation}
For the component $\Pi^\perp r$, the estimate follows from
\eqref{p:proj}, \eqref{p:Bbound}, the bound
$\|V\|_\infty\lesssim a^2$ and the boundedness of $d(\Dx)$
from $L^2$ to $H^1$. For the component $\Pi r$, we restrict the
input to $|\eta-\sigma|<1/8$ with $\sigma=\pm1$ and write
$k=\sigma+j$ for the center of the output interval. When
$|k|\ge3$, evaluating the symbol at $(a,\xi,\eta)=(0,k,\sigma)$
gives the same value for either input carrier, namely
\[
 b_j^*(0,k,\sigma)=
 \frac{2(\sgn k-k)}{k-k^3}=\frac{2}{|k|(|k|+1)}=d(k).
\]
Indeed, at $a=0$ the values $\gamma=3$ and $\omega=2$ give
$\Delta_j=\sigma^3-k^3+3j-2j=k-k^3$ and $n_j=2(\sgn k-k)$.
For $|k|=1$, the same identity $b_j^*(0,k,\sigma)=d(k)$
holds with both sides zero, by the convention $b_0^*=0$
when $k=\sigma$ and the smooth extension by zero in Step~2
when $k=-\sigma$. Since $\sup_\xi(1+|\xi|)|d'(\xi)|<\infty$
and $|\xi-k|\le|\eta-\sigma|+|s-j|$, the mean value theorem
and \eqref{p:bsym} give, for $|s-j|\le\delta/2$,
\[
 (1+|\xi|)|b_j^*(a,\xi,\eta)-d(\xi)|
 \lesssim a+|\eta-\sigma|+|s-j| .
\]
The weight $1+|\xi|$ remains comparable to $1+|k|$ along
the entire segment from $(k,\sigma)$ to $(\xi,\eta)$.
Applying Young's inequality with the first two moments in
\eqref{p:mom} now bounds the $H^1$ norm of this part of the
error by
\[
 C a^3\|r\|_2+C a^2\|(|\Dx|-1)r\|_2
 \lesssim a^3\|r\|_a .
\]
On $|s-j|>\delta/2$, \eqref{p:bsym} and the decay of $d$ give
$(1+|\xi|)|b_j^*(a,\xi,\eta)-d(\xi)|\lesssim1$ uniformly in $j$.
Since $1\le (2/\delta)^3|s-j|^3$ on this region, Young's
inequality and \eqref{p:mom} with $(l,h)=(0,3)$ bound its
contribution in $H^1$ by $C_\delta a^5\|r\|_2$, proving
\eqref{p:freeze}.

Since $d(\Dx)$ is self-adjoint and commutes with $\partial_x$,
$(d(\Dx)(Vr),\partial_x(Vr))=0$ for real $r$. Subtracting
this vanishing pairing and integrating by parts, we obtain
\eqref{p:Bquad} from \eqref{p:freeze} through the estimate
\[
 |(\cB r,\partial_x(Vr))|
 \le \|\cB r-d(\Dx)(Vr)\|_{H^1}\|Vr\|_2
 \lesssim a^5\|r\|_a^2 .
\]
\end{proof}

\subsection{Coercivity and the tangent directions}

Near the two carriers, the rescaled quadratic form is governed
by the Schr\"odinger operators in \eqref{p:L}. The constraint
on $L_+$ arises from the fixed-mass variational problem for
Weinstein's sharp interpolation inequality~\cite{Weinstein}.
To identify the null directions that require separate control,
we prove directly that for real $f,l\in H^1(\R)$ we have
\begin{equation}\label{p:spec}
 \begin{alignedat}{2}
  (L_+f,f)&\ge 0 &\quad&\text{if }(f,Q)=0,\\
  (L_-l,l)&\ge 0 &&\text{without constraint}.
 \end{alignedat}
\end{equation}
The first form vanishes precisely on
$\operatorname{span}\{\La Q,Q'\}$ within $Q^\perp$, while the
second vanishes precisely on $\operatorname{span}\{Q\}$.
For the second form, the ground-state identity for
$l\in C_c^\infty(\R)$ reads
\[
 (L_-l,l)=\int_{\R} Q(y)^2
            \left|\partial_y\left(\frac{l(y)}{Q(y)}\right)\right|^2\,dy .
\]
Nonnegativity follows by density, and the characterization
of the kernel after \eqref{p:L} gives the equality case.
Since $Q'$ has no zeros on either open half-line, applying
the same argument with $Q'$ yields $(L_+h,h)\ge0$ for
$h(0)=0$ by density in $H^1_0$ on each half-line.

For $f\perp Q$, we can impose the boundary condition $h(0)=0$
while preserving the value of the quadratic form by setting
\[
 h=f-\frac{f(0)}{(\La Q)(0)}\La Q,\quad
 (\La Q)(0)=\tfrac12 Q(0)>0.
\]
The identities $L_+\La Q=-2Q$ and $\La Q\perp Q$ imply
$(L_+f,f)=(L_+h,h)\ge0$, since the cross term and the quadratic
term in the correction both vanish. If equality holds, polarization
on $Q^\perp$ yields $(L_+f,g)=0$ for every $g\perp Q$ in $H^1$.
It follows that $L_+f$ is a multiple of $Q$, so the description
of the kernel of $L_+$ gives the asserted equality case.

To transfer these bounds to the packet, we associate to each
complex envelope $h:\R\to\mathbb C$ the real function
\[
 \cU_a h=\kk\sqrt a\big(e^{i\theta}h(y)
                      +e^{-i\theta}\overline{h(y)}\big).
\]
By \eqref{p:leadingP} and \eqref{p:tang}, the functions
$W,T_1,T_2,T_3$ agree with $\cU_a Q,\cU_a\La Q,\cU_a Q',\cU_a(iQ)$
up to errors of order $O(a)$ in $H^2$. Integrating by parts
in the oscillatory cross terms shows that their Gram matrix
converges uniformly in $X,\phi$ to $2\kk^2$ times the real Gram
matrix of $Q,\La Q,Q',iQ$, which is positive definite by linear
independence.

\begin{lemma}\label{p:coer}
For all sufficiently small $a>0$ there are uniform constants
$\mu>0$ and $C<\infty$ such that every real $r\in H^1$ with
$(r,T_j)=0$, $1\le j\le3$, satisfies
\begin{equation}\label{p:coercive}
 ((H+\cB)r,r)\ge \mu a^2\|r\|_a^2-Ca^2(r,W)^2 .
\end{equation}
\end{lemma}

\begin{proof}
\stepinproof{Reduction to the envelope}
Since $\Pi\cB\Pi=0$, each term in the expansion of $(\cB r,r)$
contains at least one factor $\Pi^\perp r$, so that
\eqref{p:proj} and \eqref{p:Bbound} give
$|(\cB r,r)|\lesssim a^3\|r\|_a^2$.

If the lemma were false, for each $n$ we could choose a
counterexample with $0<a<1/n$, $\mu=1/n$, $C=n$
and $\|r\|_a=1$. Together with $\|V\|_\infty\lesssim a^2$,
the estimate on the correction gives $((H+\cB)r,r)\ge-C_0a^2$,
so failure of the claimed inequality forces
$n(r,W)^2\le C_0+1/n$. Along this sequence we therefore
have $r\perp T_j$ for $1\le j\le3$, $(r,W)\to0$ and
\begin{equation}\label{p:bad}
 \limsup a^{-2}((H+\cB)r,r)\le0 .
\end{equation}

Writing the positive-frequency part of $r$ as
$\kk\sqrt a\,e^{i\theta}h(y)$ and using the reality of $r$,
we obtain $r=\cU_a h$ with
$\operatorname{supp}\widehat h\subset[-1/a,\infty)$.
Since the two frequency halves have disjoint interiors,
Plancherel's identity gives
\begin{equation}\label{p:isometry}
 \begin{aligned}
  2\kk^2\|h\|_{H^1}^2&=\|r\|_a^2=1,\\
  \frac{(m_a(\Dx)r,r)}{6\kk^2a^2}
  &=\int_{\R}\frac{m_a(1+a\zeta)}{3a^2}|\widehat h(\zeta)|^2\,d\zeta .
 \end{aligned}
\end{equation}
After passing to a subsequence, we have
$h\rightharpoonup h_*=f+il$ in $H^1$ and $h\to h_*$
in $L^2_{\rm loc}$. Testing against the leading terms of
$W,T_1,T_2,T_3$ and passing to the limit gives
\[
 (f,Q)=(f,\La Q)=(f,Q')=(l,Q)=0 .
\]
To justify the disappearance of the nonconstant modes here
and in the potential term below, let $g$ be a Schwartz function
and $\mathfrak m$ a monomial of degree one or two in $h,\bar h$.
The uniform $H^1$ bound gives $\|g\mathfrak m\|_{W^{1,1}}\lesssim_g1$,
so that integration by parts yields
\[
 \left|\int_{\R}e^{iky/a}g(y)\mathfrak m(h(y),\bar h(y))\,dy\right|
 \lesssim_g\frac{a}{|k|}\quad(k\ne0).
\]

\stepinproof{Limit of the quadratic form}
Since \eqref{p:factor} gives locally uniform convergence of
the multiplier in \eqref{p:isometry} to $1+\zeta^2$, weak
lower semicontinuity applies on each bounded interval.
Positivity then allows us to exhaust $\R$ and conclude that
\[
 \liminf\frac{(m_a(\Dx)r,r)}{6\kk^2a^2}
 \ge \|h_*\|_{H^1}^2 .
\]
For the potential term, the spatial localization of $Q$ allows
us to pass to the limit and obtain
\begin{equation}\label{p:potential}
 \frac{(Vr,r)}{6\kk^2a^2}\longrightarrow
    \int_{\R}Q(y)^4\big(5f(y)^2+l(y)^2\big)\,dy .
\end{equation}
Indeed, \eqref{p:leadingP} gives $V=5(\cU_a Q)^4+O_{L^\infty}(a^3)$,
and Step~1 shows that only the constant angular coefficient
contributes in the limit. Local $L^2$ convergence and the decay
of $Q$ allow us to replace $h$ by $h_*$ in that coefficient.
For the resulting product
\[
 (e^{i\theta}+e^{-i\theta})^4
 (e^{i\theta}h_*+e^{-i\theta}\overline{h_*})^2
\]
the constant angular coefficient is
$12|h_*|^2+4(h_*^2+\overline{h_*}^{\,2})=20f^2+4l^2$,
which, after multiplication by $5\kk^4/6=1/4$,
gives the two weights in \eqref{p:potential}.

Combining these limits with \eqref{p:bad} and the bound on
$\cB$, we find that $(L_+f,f)+(L_-l,l)\le0$. The equality
cases in \eqref{p:spec} and the four orthogonality conditions
then force $h_*=0$, so that $(Vr,r)=o(a^2)$ by
\eqref{p:potential}. On the original sequence, however,
\eqref{p:mbd} gives $(m_a(\Dx)r,r)\ge d_0a^2\|r\|_a^2=d_0a^2$,
which together with the bound $(\cB r,r)=O(a^3)$ contradicts
\eqref{p:bad}.
\end{proof}

To estimate the coupling between the coercive subspace and
the tangent directions, we now transfer the identities
$L_+\La Q=-2Q$ and $L_+Q'=L_-Q=0$ to the packet with an
error of order $a^3$.

\begin{lemma}\label{p:tanlemma}
The action of the corrected form on the three tangents satisfies,
for real $r\in H^1$ and $1\le j\le3$,
\begin{equation}\label{p:tanbd}
 \left|((H+\cB)r,T_j)+6a^2\mathbf1_{\{j=1\}}(r,W)\right|
 \lesssim a^3\|r\|_a .
\end{equation}
\end{lemma}

\begin{proof}
For a fixed Schwartz envelope $h$, Taylor expansion of
\eqref{p:factor} at $\pm1$ gives
\[
 m_a(\Dx)\cU_a h=3a^2\cU_a(h-h'')+O_{L^2}(a^3).
\]
For $|a\zeta|\le1/4$, the error in the symbol at
$1+a\zeta$ is bounded by $Ca^3(1+|\zeta|)^3$, and evenness
gives the same bound at the other carrier. The rapid decay
of $\widehat h$ controls the remaining contribution from
$|a\zeta|>1/4$.

With $h_1=\La Q$, $h_2=Q'$ and $h_3=iQ$, the fundamental
harmonics of $T_j$ differ from $\cU_a h_j$ by $a\cU_a h_a$
with $h_a$ uniformly Schwartz, so the expansion above bounds
the image of this error under $m_a(\Dx)$ by $O(a^3)$ in $L^2$.

The higher harmonics of $T_j$ have total $H^2$ norm $O(a^2)$,
so their images under $m_a(\Dx)$ pair with $\Pi^\perp r$ at
a cost of $O(a^3\|r\|_a)$ by \eqref{p:proj}. On the support of
$\Pi$, the separation $|\xi-k|\ge |k|-9/8$ for $|k|\ge3$
leads by Plancherel's identity to the estimate
\[
 \|\Pi(\sqrt a\,e^{ik\theta}g_k(y))\|_2
 \le \frac{a}{|k|-\frac98}\|\partial_y g_k\|_2 .
\]
The seminorm bounds give
$\sum_{|k|\ge3}\|\partial_y g_k\|_2=O(a^2)$
by Proposition~\ref{p:approx}, so the boundedness of $m_a$
on the carrier intervals yields the same pairing estimate
there.

For the potential term, the bounds $V-5(\cU_a Q)^4=O_{L^\infty}(a^3)$
and $T_j-\cU_a h_j=O_{L^2}(a)$ imply
$VT_j=5(\cU_a Q)^4\cU_a h_j+O_{L^2}(a^3)$.
By the identity $5\kk^4(6h+4\overline h)=3(5\real h+i\imag h)$,
the fundamental harmonics of the leading term are
$3a^2\cU_a(Q^4(5\real h_j+i\imag h_j))$, while the remaining
harmonics satisfy the preceding pairing estimate.
For the correction, the identity $\Pi\cB\Pi=0$ gives
\[
 |(\cB r,T_j)|\lesssim a^2\big(\|\Pi^\perp r\|_2\|T_j\|_2
             +\|r\|_2\|\Pi^\perp T_j\|_2\big)
 \lesssim a^3\|r\|_a,
\]
since the same Fourier tail bounds yield
$\|\Pi^\perp T_j\|_2\lesssim a^2$. Combining the multiplier,
potential and correction terms, we conclude that
\[
 ((H+\cB)r,T_j)
 =3a^2\big(r,\cU_a(L_+\real h_j+iL_-\imag h_j)\big)
       +O(a^3\|r\|_a).
\]
Since $L_+\La Q=-2Q$ and $L_+Q'=L_-Q=0$, only the scaling
direction contributes at leading order. In that term we may
replace $\cU_a Q$ by $W$ at a cost of $O(a)$ in $L^2$,
which gives \eqref{p:tanbd}.
\end{proof}

\subsection{Evolution of the four scalar components}

To obtain the following backward estimate, we must control
separately the four scalar components left undetermined by
Lemma~\ref{p:coer}, namely the three coefficients along the
tangent vectors in \eqref{p:tang} and the pairing of the
remainder with $W$.

\Needspace{12\baselineskip}
\begin{proposition}\label{p:estimate}
For the fixed packet and trajectory there exist $B,C>0$ and
$s_0$ with the following property. Suppose that $u$ is a real
solution of \eqref{p:main} on $[s,T]$ with $s\ge s_0$, $u(T)=W(T)$
and $u\in C([s,T],H^m(\R))$ for every integer $m\ge1$.
If the difference satisfies
\begin{equation}\label{p:comparison}
 w=u-W,\quad b_0(\tau):=\|w(\tau)\|_{H^1}\le a(\tau)^9
                   \quad(s\le\tau\le T),
\end{equation}
then
\begin{equation}\label{p:backward}
 b_0(s)\le C a(s)^{-2}
 \int_s^T\left(\frac{a(s)}{a(\tau)}\right)^B
            \frac{\|\prox(\tau)\|_{H^1}}{a(\tau)}\,d\tau .
\end{equation}
\end{proposition}

We prove Proposition~\ref{p:estimate} in Section~\ref{p:energyproof}
by combining a modified energy estimate for the remainder with
the bounds \eqref{p:Gamma} and \eqref{p:pdot} on the evolution
of the four scalar components. We derive these bounds in the
rest of this subsection, beginning with the evolution of the
tangent vectors.

For this purpose we introduce the linearization about $W$ and
the logarithmic derivative of $a$, given respectively by
\[
 \mathcal D_t h=h_t-Lh+\partial_x(V h),
 \quad \eta=-3a^2 b(a).
\]
Along the flow of
$Y=\eta a\partial_a-\gamma\partial_X+(1-3a^2)\partial_\phi$
in \eqref{p:vel}, the row vector $\mathbf T$ of tangents satisfies
\begin{equation}\label{p:matrix}
 \mathcal D_t\mathbf T=\mathbf T C_a+\mathbf L,\quad
 C_a=\begin{pmatrix}
  -a\eta'&0&0\\ -a^2\gamma'&-\eta&0\\ 6a^2&0&0
 \end{pmatrix},\quad
 \|\mathbf L\|_{H^1}\lesssim a^6 .
\end{equation}
The primes in the first column denote differentiation with
respect to $a$. To compute the matrix entries, we write
$T_j=Z_jW$ with
$(Z_1,Z_2,Z_3)=(a\partial_a,-a^{-1}\partial_X,\partial_\phi)$
and differentiate \eqref{p:error} in these directions to obtain
\[
 \mathcal D_t T_j=[Y,Z_j]W+Z_j\prox.
\]
The columns of $C_a$ are the coefficients in the expansions
\[
 \begin{aligned}
  [Y,Z_1]&=-a\eta' Z_1-a^2\gamma' Z_2+6a^2 Z_3,\\
  [Y,Z_2]&=-\eta Z_2,\quad [Y,Z_3]=0 .
 \end{aligned}
\]
The error in this evolution comes from the residual, whose
derivatives at fixed $x$ are
\[
 (Z_1,Z_2,Z_3)\prox
 =3a^{\frac52}\big((\tfrac52+a\partial_a+y\partial_y)\Res,
                 \Res_y,\Res_\theta\big).
\]
The bounds for $\Res$ and $\partial_a\Res$ in
Proposition~\ref{p:approx} therefore give $\mathbf L=O(a^\infty)$
in $H^1$, while \eqref{p:tang} and \eqref{p:vel} yield
$\|\mathbf T\|_{H^m}+\|\partial_t\mathbf T\|_{H^m}\lesssim_m1$
for every $m$.

The mass constraint gives a further property of the tangents
that we need for the component along $W$, namely
\begin{equation}\label{p:tmass}
 (T_j,W)=O(a^\infty),\quad 1\le j\le3 .
\end{equation}
Since $Z_jM(W)=2(T_j,W)$, we differentiate the expansion of
$M(W)$ obtained in Step~\ref{p:physicalstep} of the proof of
Proposition~\ref{p:approx}.
The zero angular mode $2\kk^2\mav(a)$ has a constant Taylor
series, so its derivative vanishes to every order. On the other
modes $Z_j$ either differentiates the amplitude or introduces
a factor bounded by $|k|(1+|y|)/a$. Since the differentiated
amplitudes retain summable Schwartz bounds, one additional
integration by parts absorbs this factor.

We now decompose the error by orthogonal projection onto the
tangent space in real $L^2$, writing
\[
 w=r+\mathbf T d,\quad d\in\R^3,\quad r\perp T_j,\quad
 p=(r,W),\quad R_a=\|r\|_a .
\]
The uniform invertibility of the tangent Gram matrix and the
definition of the weight in \eqref{p:norm} imply
\begin{equation}\label{p:gram}
 |d|+\|r\|_{H^1}\lesssim b_0,\quad
 R_a\lesssim a^{-1} b_0,\quad b_0\lesssim R_a+|d|.
\end{equation}
To track the evolution of $d$ and $r$ in this moving basis, we set
\[
 N=(W+w)^5-W^5-V w,\quad
 \Gamma=\dot d+C_a d,\quad \epsilon=\|\prox\|_{H^1}.
\]
Since the remainder is at least quadratic in the error, Sobolev
embedding and the uniform bound on $W$ give $\|N\|_2\lesssim b_0^2$.
Using \eqref{p:matrix} to subtract the evolution of $\mathbf T d$
from that of $w$, we obtain
\begin{equation}\label{p:compmod}
 \mathcal D_t w=-\partial_x N-\prox,\quad
 \mathcal D_t r=-\partial_x N-\prox-\mathbf T\Gamma-\mathbf L d .
\end{equation}
The linearized flow preserves the tangent space up to the error
$\mathbf L$, while $V W_x=\partial_x(W^5)$ cancels the leading
potential term in the mass equation. We use these cancellations
to show that, with constants independent of $s,T$,
\begin{align}
 |\Gamma|&\lesssim a^2R_a+a^6|d|+b_0^2+\epsilon,\label{p:Gamma}\\
 |\dot p|&\lesssim a^6(R_a+|d|)+b_0^2+\epsilon.\label{p:pdot}
\end{align}
For the first bound, we set $\mathsf G_{jk}=(T_j,T_k)$ and
differentiate $(r,T_j)=0$ in time, obtaining from
\eqref{p:compmod} the identity
\begin{align*}
 (\mathsf G\Gamma)_j
  ={}&(r,(T_j)_t-LT_j)+(V r+N,\partial_x T_j)\\
     &-(\prox+\mathbf L d,T_j).
\end{align*}
Here skew symmetry moves $L$ onto $T_j$, and integration by
parts moves the derivative off $V r+N$. By \eqref{p:matrix}
and $\|V\|_{W^{1,\infty}}\lesssim a^2$, we have
$\|(T_j)_t-LT_j\|_2\lesssim a^2$, so the terms linear in $r$
are $O(a^2R_a)$. Applying \eqref{p:matrix} and the bound on $N$
to the remaining terms gives \eqref{p:Gamma} since $\mathsf G$
has a uniformly bounded inverse.

When we differentiate $p$ using $W_t=LW-\partial_x W^5+\prox$,
skew symmetry cancels the Airy terms and $V W_x=\partial_x W^5$
cancels the terms involving $V$, leaving
\[
 \dot p=(N,W_x)+(r,\prox)
                  -(\prox+\mathbf T\Gamma+\mathbf L d,W).
\]
By \eqref{p:tmass}, $|(\mathbf T\Gamma,W)|\lesssim a^4|\Gamma|$,
so the term $a^2R_a$ in \eqref{p:Gamma} contributes at most
$Ca^6R_a$ to the mass equation. Since
$\|\prox\|_{H^1}+\|\mathbf L\|_{H^1}\lesssim a^6$, the remaining
terms give \eqref{p:pdot}, which allows us to control $a^{-1}p$
in the weighted energy.

\subsection{Modified energy and proof of the backward estimate}\label{p:energyproof}

\begin{proof}[Proof of Proposition~\ref{p:estimate}]
\stepinproof{The nonlinear correction}
Coercivity requires the quadratic form to act on $r$, while the
derivative of the nonlinear potential must reproduce $N$ in
\eqref{p:compmod}. We therefore retain the full error $w$ in
the potential and define the modified energy by
\begin{equation*}
 \begin{split}
  J&=\tfrac{1}{2}((H+\cB)r,r)
     -\int_{\R}\mathcal P_3(W(x),w(x))\,dx,\\
  \mathcal P_3(W,w)&=\tfrac{1}{6}
      \big((W+w)^6-W^6-6W^5w-15W^4w^2\big).
 \end{split}
\end{equation*}
Since $\mathcal P_3$ is at least cubic in $w$ and $W$ is bounded,
Sobolev embedding gives $\|\mathcal P_3(W,w)\|_1\lesssim b_0^3$.
Combining this bound with \eqref{p:coercive}, \eqref{p:mbd} and
\eqref{p:Bbound}, we obtain
\begin{equation}\label{p:compJ}
 \mu_0 a^2R_a^2-C a^2p^2-C b_0^3
             \le J\le C a^2R_a^2+C b_0^3
\end{equation}
for some $\mu_0>0$ at all sufficiently late times. To propagate
this control backward from the terminal time, we shall prove
the derivative estimate
\begin{equation}\label{p:Jdot}
 |\dot J|\lesssim a^5 R_a^2+a^3p^2+a^7 |d|R_a
                      +b_0^3+(aR_a+b_0^2)\epsilon .
\end{equation}

Since $\partial_w\mathcal P_3=N$ and $w_t=r_t+(\mathbf T d)_t$,
the terms containing $r_t$ combine into
$(H r-N,r_t)+(\cB r,r_t)$. To exploit the cancellation in the
first pairing, we write \eqref{p:compmod} as
\[
 r_t=\partial_x(H r-N)+A r-E_*,
 \quad E_*=\prox+\mathbf T\Gamma+\mathbf L d .
\]
Skew symmetry eliminates $\partial_x(H r-N)$ from the first
pairing, while in the second we keep the Airy generator $L$
separate to recover the commutator in \eqref{p:Bder}.
Combining the two pairings with the coefficient derivatives yields
\begin{align}
 \dot J={}&\tfrac{1}{2}\big((\partial_t m_a(\Dx)-V_t+
        [A,V]+\cB_t+[\cB,L])r,r\big)\notag\\
  &-(\cB r,\partial_x(V r))
    -(N,Ar+(\mathbf T d)_t)\notag\\
  &-(\partial_W\mathcal P_3,W_t)-(\cB r,\partial_x N)\notag\\
  &-((H+\cB)r,E_*)+(N,E_*).
 \label{p:Jidentity}
\end{align}
In particular, the signs of the two commutators in the first line
follow from the identities
\[
 2(H r,Ar)=([A,V]r,r),\quad
 2(\cB r,Lr)=([\cB,L]r,r).
\]

\stepinproof{Estimate of the derivative}
Proposition~\ref{p:Blemma} and \eqref{p:mbd} bound the first
line of \eqref{p:Jidentity} and the term $-(\cB r,\partial_x(V r))$
by $Ca^5R_a^2$. For the nonlinear terms, we use
$\|\partial_W\mathcal P_3\|_1\lesssim b_0^3$ and
$\|Ar\|_2\lesssim b_0$ along with the bound obtained from
\eqref{p:gram} and \eqref{p:Gamma}, namely
\[
 \|(\mathbf T d)_t\|_2+\|E_*\|_2\lesssim b_0+\epsilon .
\]
Moving the derivative in $\partial_x N$ onto $\cB r$ allows us
to apply \eqref{p:Bbound} and \eqref{p:gram}, giving
\[
 |(\cB r,\partial_x N)|
 \le \|\partial_x\cB r\|_2\|N\|_2\lesssim a^2 b_0^3 .
\]
Together with $\|W_t\|_\infty\lesssim1$, these estimates bound
the total contribution of $N$ and $\partial_W\mathcal P_3$ by
$C(b_0^3+b_0^2\epsilon)$.

For the remaining pairing of $(H+\cB)r$ with $E_*$, we use
\eqref{p:mbd} to obtain
$\|m_a(\Dx)^{1/2}r\|_2\lesssim aR_a$ and
$\|m_a(\Dx)^{1/2}h\|_2\lesssim\|h\|_{H^1}$.
Combined with $\|V\|_\infty+\|\cB\|_{2\to2}\lesssim a^2$, these
bounds give the dual estimate
\[
 |((H+\cB)r,h)|\lesssim a R_a\|h\|_{H^1} .
\]
This bounds the contribution of $\prox$ and $\mathbf L d$ by
$CaR_a(\epsilon+a^6|d|)$, while the sharper estimates
\eqref{p:tanbd} and \eqref{p:Gamma} bound that of $\mathbf T\Gamma$ by
\[
 C(a^3R_a+a^2|p|)
         (a^2R_a+a^6|d|+b_0^2+\epsilon).
\]
The factor $a^2R_a$ produces a term of size $a^5R_a^2$ and a
mixed term controlled by $2a^4|p|R_a\le a^5R_a^2+a^3p^2$.
The inequalities $|p|\lesssim R_a$ and $aR_a\lesssim b_0$ bound
the remaining products by $C(a^7|d|R_a+b_0^3+aR_a\epsilon)$,
which proves \eqref{p:Jdot}.

\stepinproof{Choice of weights}
Since the coupling $6a^2d_1$ in the phase equation exceeds the
target rate $a^3$, we give $d_3$ one more power of $a$ than
$d_1$. To absorb $a^3p^2$ after dividing \eqref{p:Jdot} by
$a^2$, we also weight $p$ by $a^{-1}$, so that the new variables are
\[
 \delta=(a d_1,a d_2,a^2 d_3),\quad P_0=\frac{p}{a},
\]
and the two quantities to be compared are
\[
 G^2=R_a^2+|\delta|^2+P_0^2,\quad
 \mathcal F=\frac{J}{a^2}+|\delta|^2+P_0^2 .
\]
The bound $|p|\le\|r\|_2\|W\|_2\lesssim b_0$ and \eqref{p:gram}
give $G\lesssim a^{-1}b_0$, while $|d|\le a^{-2}|\delta|$
yields the reverse estimate $b_0\lesssim a^{-2}G$.
Combining the latter with the smallness assumption
\eqref{p:comparison}, we obtain
\begin{equation}\label{p:absorb}
 a^{-2}b_0^3\lesssim a^{-6}b_0 G^2\le a^3 G^2,\quad
 b_0^2\lesssim a^7G .
\end{equation}
After division by $a^2$, the negative terms in \eqref{p:compJ}
are therefore bounded in absolute value by $Ca^2P_0^2+Ca^3G^2$,
so $\mathcal F\asymp G^2$ at all sufficiently late times.

\stepinproof{Differential inequality}
With $D_a=\operatorname{diag}(a,a,a^2)$, the equation for
$\delta=D_a d$ involves $D_aC_aD_a^{-1}$ and $\dot D_aD_a^{-1}$.
Both matrices are $O(a^3)$, since conjugation changes only the
$(3,1)$ entry of $C_a$, from $6a^2$ to $6a^3$, and the scale
has logarithmic derivative of the same order.
For the source terms, \eqref{p:Gamma}, \eqref{p:pdot} and
\eqref{p:absorb} give
\[
 |D_a\Gamma|+\frac{|\dot p|}{a}
 \lesssim a^3R_a+a^5|d|+\frac{b_0^2+\epsilon}{a}
 \lesssim a^3G+\frac{\epsilon}{a},
\]
where the last inequality follows from $a^5|d|\le a^3|\delta|$
and the definition of the weighted norm. Substituting these
bounds into the evolution equations
\[
 \dot\delta=D_a\Gamma+
  (\dot D_aD_a^{-1}-D_aC_aD_a^{-1})\delta,\quad
 \dot P_0=\frac{\dot p}{a}-\frac{\dot a}{a}P_0,
\]
we obtain $|\dot\delta|+|\dot P_0|\lesssim a^3G+a^{-1}\epsilon$.
Combining this estimate with \eqref{p:Jdot}, \eqref{p:absorb}
and the equivalence $\mathcal F\asymp G^2$ yields
\[
 |\dot{\mathcal F}|\lesssim a^3\mathcal F+
                             a^{-1}\epsilon\sqrt{\mathcal F}.
\]
Indeed, after dividing \eqref{p:Jdot} by $a^2$, we control the
mixed term, the mass term and the residual by
\[
 \frac{a^7|d|R_a}{a^2}\le a^3|\delta|R_a,\quad
 \frac{a^3p^2}{a^2}=a^3P_0^2,\quad
 \frac{aR_a+b_0^2}{a^2}\lesssim \frac{G}{a}.
\]
Since $\dot a/a=O(a^3)$, the additional term from
differentiating $a^{-2}$ contributes at most
$Ca^3|J|/a^2\lesssim a^3 G^2$.

\stepinproof{Integration backward in time}
To integrate through possible zeros of $\mathcal F$, we set
$F_\lambda=(\mathcal F+\lambda^2)^{1/2}$ for $\lambda>0$.
The differential inequality for the modified energy then yields
$-\dot F_\lambda\le C a^3 F_\lambda+C a^{-1}\epsilon$ with terminal
value $F_\lambda(T)=\lambda$ since $w(T)=0$. To control the
integrating factor for $s\le\tau\le T$, we use \eqref{p:mon}
to obtain
\[
 \int_s^\tau a(\zeta)^3\,d\zeta
         \le \frac{1}{2c}\log\frac{a(s)}{a(\tau)} .
\]
The integrating factor from $\tau$ back to $s$ is thus bounded
by $\bigl(a(s)/a(\tau)\bigr)^B$ with $B=C/(2c)$
independent of $T$. For each fixed $T$, the terminal contribution
is at most $\lambda\bigl(a(s)/a(T)\bigr)^B$ and therefore
vanishes as $\lambda\downarrow0$. Taking this limit in the
integrated inequality and using $\mathcal F\asymp G^2$, we obtain
\[
 G(s)\lesssim
 \int_s^T\left(\frac{a(s)}{a(\tau)}\right)^B
           \frac{\epsilon(\tau)}{a(\tau)}\,d\tau .
\]
The comparison of the original $H^1$ norm with the weighted norm,
$b_0(s)\lesssim a(s)^{-2}G(s)$, now yields \eqref{p:backward}.
\end{proof}

\section{Construction of the counterexample}\label{p:limit}

We construct an exact solution by solving \eqref{p:main}
backwards from $u_T(T)=W(T)$ and applying Proposition~\ref{p:estimate}
to control $u_T-W$ on $[t_0,T]$ with $t_0$ independent of $T$.
While two derivatives and one spatial moment suffice for
compactness at $t_0$, higher derivatives and polynomial weights
ensure that the limiting data are Schwartz. In
Section~\ref{p:passage} we pass to the limit as $T\to\infty$
and use the concentration of the Fourier mass near $\pm1$ to
rule out \eqref{p:sr} along every sequence of times tending to
infinity.

\subsection{Uniform estimates from terminal data}

For the continuation argument we need a local existence time
depending only on an $H^1$ bound, independently of the higher
derivatives. For $z_t+z_{xxx}=\partial_x F$ on a compact
interval $I$ containing $t_*$, the Airy estimates of
Kenig~et~al.~\cite{KPV91,KPV}, in the form given in
\cite[Lemma~2.1]{KKSV}, yield
\begin{equation}\label{p:KPV}
 \|z\|_{L_t^\infty L_x^2}+\|z\|_{L_x^5L_t^{10}}
 \lesssim \|z(t_*)\|_2+\|F\|_{L_x^1L_t^2},
\end{equation}
where the time norms are taken over $I$. To see how the length
of the interval depends on the data, suppose that
$\|f\|_{H^1}\le M$ and that $I$ contains zero and has length
$\delta\le1$. Splitting the free evolution at frequency $N$,
we apply \eqref{p:KPV} to the high frequencies and Bernstein's
inequality to the low frequencies to obtain
\[
 \|e^{-t\partial_x^3}f\|_{L_x^5L_t^{10}(I)}
       \lesssim \frac{M}{N}+C_N M\delta^{\frac1{10}}.
\]
The gain at low frequencies follows by integrating the time
derivative from zero, which bounds the $L_x^5L_t^\infty(I)$ norm
by $C_NM$ and hence gives the factor $\delta^{1/10}$.
Writing $S(I)=L_x^5L_t^{10}(I)$ and $Y(I)=C(I,L^2)\cap S(I)$,
we first choose $N$ large and then $\delta$ small enough to make
the free $S(I)$ norm at most $\eta$, where $5C(2\eta)^4<1/2$
for the constant in \eqref{p:KPV}. Since the product of five
functions in $S(I)$ belongs to $L_x^1L_t^2$, the Duhamel map
is a contraction on the closed subset of $Y(I)$ on which the
$S(I)$ norm is at most $2\eta$. To verify continuity of the
integral term in $L^2$, it suffices by \eqref{p:KPV} to
approximate the source by smooth compactly supported functions.

The same interval suffices to propagate $H^m$ regularity,
since the only term containing an $m$th derivative in
$\partial_x^m(u^5)$ is $5u^4\partial_x^m u$.
In the $Y(I)$ estimate for the differentiated Picard iterates,
this term contributes a coefficient of at most
$5C(2\eta)^4<1/2$, independently of $m$. All other terms
involve only lower derivatives in $S(I)$, so induction gives
uniform bounds at order $m$. To prove convergence of the
iterates $u_n$, we estimate the differences
$D_{n,k}=\|\partial_x^m(u_n-u_k)\|_{Y(I)}$. Every term in the
difference of the differentiated nonlinearities except
$5u_n^4\partial_x^m(u_n-u_k)$ contains a lower-order difference,
so the induction hypothesis yields
\[
 D_{n+1,k+1}\le 5C(2\eta)^4D_{n,k}+o_{n,k\to\infty}(1).
\]
Since the coefficient of the leading term is strictly less
than one, taking the upper limit as both indices tend to
infinity shows that the iterates are Cauchy. When the initial
data differ, the additional term is bounded by $C$ times their
$H^m$ distance, giving continuous dependence on the same interval
in either time direction.

To see that uniqueness holds throughout the energy space,
observe that for any solution $u\in C(I,H^1)$ the forcing
$-\partial_x(u^5)$ belongs to $L_t^1L_x^2$. The homogeneous
Airy estimate and Duhamel's formula then imply $u\in S(I)$,
so subdivision into intervals of small $S$ norm gives
uniqueness in $C(I,H^1)$.

We now apply this local theory along the trajectory of
Section~\ref{p:back}. Since $x=X+y/a$, the asymptotics
in \eqref{p:phase} give $|x|\lesssim a^{-3}(1+|y|)$, and
Proposition~\ref{p:approx} together with \eqref{p:error} yields,
for all integers $j,m\ge0$,
\begin{equation}\label{p:eflat}
 \|W\|_{H^m}\lesssim_m1,\quad
 \|x^j\partial_x^m W\|_\infty\lesssim_{j,m}a^{\frac12-3j},
 \quad \|x^j\partial_x^m \prox\|_2=O(a^\infty).
\end{equation}
We now compare the solution $u_T$ with terminal value $W(T)$
to the packet by estimating the difference $w=u_T-W$. Since
$W(T)$ is Schwartz, persistence of regularity gives
$u_T\in C(I,H^m)$ for every $m$ on each compact subinterval $I$
of its $H^1$ lifespan, as required by Proposition~\ref{p:estimate}.
To integrate the error for $L>3$, we change variables according
to \eqref{p:mon} and obtain
\begin{equation}\label{p:inttail}
 \int_s^T a(\tau)^L\,d\tau
 \le\frac1{2c}\int_{a(T)}^{a(s)} z^{L-4}\,dz
 \le\frac{a(s)^{L-3}}{2c(L-3)}.
\end{equation}
On any interval $[s,T]$ satisfying \eqref{p:comparison}, we can
thus combine \eqref{p:backward} with \eqref{p:eflat} to obtain,
for $K>B+4$ and all sufficiently large $s$,
\begin{equation}\label{p:rate}
 \|w(s)\|_{H^1}\lesssim_K
 a(s)^{B-2}\int_s^T a(\tau)^{K-B-1}\,d\tau
 \lesssim_K a(s)^{K-6}.
\end{equation}
The crucial point is that Proposition~\ref{p:approx} gives
every order of accuracy for the same packet, so we may choose
$K$ after fixing the exponent $B$ in \eqref{p:backward}.
Taking $K>\max\{B+4,15\}$ improves the bound $a(s)^9$ to
$a(s)^9/2$ for $s\ge t_0$, where $t_0$ is independent
of $T$.

The estimate \eqref{p:comparison} holds near $T$ because
$w(T)=0$, so we can consider the maximal terminal interval
on which it holds. If the left endpoint $s$ of this interval
were greater than $t_0$, the uniform $H^1$ bound would allow
continuation past $s$, and the strict improvement would preserve
\eqref{p:comparison} on the extended interval. It follows that
$u_T$ exists on $[t_0,T]$, where applying \eqref{p:rate} with
arbitrarily large $K$ gives $\|w\|_{H^1}=O(a^\infty)$ uniformly
in $T$.

\subsection{Higher derivatives and polynomial weights}

To extend this decay to higher derivatives, fix $m\ge2$,
write $w_j=\partial_x^j w$ and consider a terminal interval on
which $\|w\|_{H^m}\le1$. Such an interval exists by smoothness
and the terminal condition $w(T)=0$. Interpolation with the
$H^1$ estimate gives $\|w\|_{H^{m-1}}=O(a^\infty)$, so the
one-dimensional Sobolev inequality yields
\[
 \|w_j\|_\infty^2\le2\|w_j\|_2\|w_{j+1}\|_2=O(a^\infty)
 \quad(0\le j<m).
\]
In the time derivative of $\|w_m\|_2^2/2$, the only
term that these estimates do not control involves
$\int_{\R}V_xw_m^2\,dx$. To cancel this term using the Airy
part of the evolution, we introduce the modified energy
\[
 J_m=\frac12\|w_m\|_2^2
 -\frac{2m+1}{6}\int_{\R}V w_{m-1}^2\,dx .
\]
The coefficient of the correction is chosen so that both the
correction itself and the time derivative of the modified energy
satisfy
\begin{equation}\label{p:higherbound}
 \left|J_m-\tfrac12\|w_m\|_2^2\right|+|\dot J_m|=O(a^\infty).
\end{equation}
Since the correction involves only $w_{m-1}$, its bound follows
directly from interpolation. To estimate the derivative of the
principal term, we first apply the Leibniz rule and integrate
by parts to obtain
\[
 -(w_m,\partial_x^{m+1}(V w))
  =-\left(m+\tfrac12\right)\int_{\R}V_x w_m^2\,dx
      +O(a^\infty).
\]
Every term with at least two derivatives on $V$ is absorbed
into the error because it contains a derivative of $w$ of order
less than $m$. In the nonlinear remainder we separate the term
containing $w_{m+1}$ by writing $N_w=5((W+w)^4-W^4)$, which
leads to the estimate
\[
 \|\partial_x^{m+1}N-N_w w_{m+1}\|_2
       +\|\partial_xN_w\|_\infty=O(a^\infty).
\]
Indeed, each product in the difference contains at least two
factors involving $w$ and, since $m\ge2$, at most one factor
of order $m$. We may therefore put a highest derivative of
$w$ in $L^2$ and use the preceding $L^\infty$
bounds for the other factors. For the remaining term, an
integration by parts transfers the derivative from $w_{m+1}$
to the coefficient and gives
\[
 -(w_m,N_w w_{m+1})=\frac12\int_{\R}(\partial_x N_w)w_m^2\,dx .
\]
By \eqref{p:eflat}, the source contributes at most
$\|w_m\|_2\|\partial_x^m\prox\|_2=O(a^\infty)$, leaving only
the leading potential term to be controlled. To see how this
term cancels, we differentiate the correction and obtain
\begin{align*}
 \frac12\frac{d}{dt}\int_{\R}V w_{m-1}^2\,dx
 &=-\frac32\int_{\R}V_x w_m^2\,dx +\frac12\int_{\R}
    (V_t+V_{xxx})w_{m-1}^2\,dx\\
 &\quad-(V w_{m-1},
   \partial_x^m(V w+N)+\partial_x^{m-1}\prox).
\end{align*}
To estimate the second term, we use $V=5W^4$ and
\eqref{p:error} to write
\[
 V_t=20W^3\bigl(\prox-W_{xxx}-\partial_x(W^5)\bigr).
\]
It follows from \eqref{p:eflat} and Sobolev embedding that
$\|V_t\|_\infty+\|V_{xxx}\|_\infty\lesssim1$. For the last term,
we use $Vw+N=(W+w)^5-W^5$ and the algebra property of $H^m$
to obtain $\|\partial_x^m(Vw+N)\|_2\lesssim_m1$ on the interval
where $\|w\|_{H^m}\le1$. Together with \eqref{p:eflat} and
$\|w_{m-1}\|_2=O(a^\infty)$, these bounds show that the last
two terms are $O(a^\infty)$. Multiplying the first term by
$-(2m+1)/3$ cancels the contribution of $V_x w_m^2$ to the
derivative of $\|w_m\|_2^2/2$, proving \eqref{p:higherbound}.

For any integer $L\ge1$, we apply \eqref{p:higherbound}
with an error of order $O(a^{2L+3})$ to account for the loss
of three powers upon integration. Since $J_m(T)=0$, the
integral bound \eqref{p:inttail} gives
$|J_m(t)|\lesssim_{m,L}a(t)^{2L}$ and hence
$\|w(t)\|_{H^m}\lesssim_{m,L}a(t)^L$. With $L=1$ this
improves the assumed bound to $1/2$ at sufficiently late
times, so continuity extends the interval back to a time
depending only on $m$. For each larger $L$ the same argument
then gives the desired decay from a possibly later time,
still uniformly in $T$.

Having obtained decay at every derivative order, we can now
argue by induction on the weight $j$. At each step we establish
the estimates for all derivative orders, since the Airy
commutator at weight $j$ requires two additional derivatives
at weight $j-1$. For fixed $j\ge1$ and $m\ge0$, we introduce
the truncated weight and the corresponding sum of norms,
defined for $R\ge1$ by
\[
 \rho_R(x)=x^j\chi_1\left(\frac{x}{R}\right),\quad
 Y_R(t)=\sum_{l=0}^m\|\rho_R w_l(t)\|_2,
\]
where $\chi_1$ is smooth, compactly supported and equal to
one near the origin. The first three derivatives of $\rho_R$
are bounded by $C_j(1+|x|)^{j-1}$ independently of $R$, so
for $0\le l\le m$ the commutator $[\partial_x^3,\rho_R]w_l$
is $O(a^\infty)$ in $L^2$ by the lower-weight estimates
through derivative order $m+2$.

In each term of $\rho_R\partial_x^{l+1}((W+w)^5-W^5)$
containing both $W$ and $w$, we place the weight on a derivative
of $W$ and estimate that factor in $L^\infty$ by \eqref{p:eflat}.
The resulting power of $a^{-1}$ is absorbed by the unweighted
$L^2$ bound for a derivative of $w$, which decays to every order.
In each term of $\partial_x^{l+1}(w^5)$, at least one factor
has order at most $l$ and can therefore carry the weight,
while the other four are controlled in $L^\infty$ by the
bounds through order $m+2$. Applying the Airy group to the
equation for $\rho_R w_l$ and using the terminal condition
$Y_R(T)=0$ together with \eqref{p:eflat}, we obtain
\[
 Y_R(t)\le\int_t^T C_{j,m,L}a(s)^L\big(1+Y_R(s)\big)\,ds
\]
for each fixed $L$ and all sufficiently large $t\le T$.
When $L>3$, Gronwall's inequality and \eqref{p:inttail} give
$Y_R(t)\le \exp(C_{j,m,L}'a(t)^{L-3})-1\lesssim_{j,m,L}a(t)^{L-3}$
uniformly in $R$ and $T$. Applying Fatou's lemma as $R\to\infty$
removes the cutoff, and the freedom to choose $L$ arbitrarily
large completes the induction.

\begingroup
\setlength{\abovedisplayskip}{6pt plus 2pt minus 2pt}
\setlength{\belowdisplayskip}{6pt plus 2pt minus 2pt}
\subsection{Passage to the limit and proof of Theorem~\ref{p:fail}}\label{p:passage}

Although the starting times of the weighted estimates may
depend on the orders of differentiation and of the weight,
compactness requires only the cases $(j,m)=(0,2)$ and $(1,0)$
at a common time. Increasing $t_0$ once to accommodate these
two estimates and using the Schwartz regularity of $W(t_0)$,
we obtain
\[
 \sup_{T\ge t_0}\big(\|u_T(t_0)\|_{H^2}
                   +\|x u_T(t_0)\|_2\big)<\infty .
\]
Rellich's theorem gives compactness in $L^2$ on bounded
intervals, and the uniform tail bound
$\|u_T(t_0)\|_{L^2(|x|>R)} \le R^{-1}\|xu_T(t_0)\|_2$
allows us to choose $T_n\to\infty$ so that $u_{T_n}(t_0)$
is Cauchy in $L^2(\R)$. Applying
$\|g\|_{H^1}^2\le\|g\|_2\|(1-\partial_x^2)g\|_2$ to differences
and using the uniform $H^2$ bound then gives strong convergence
in $H^1(\R)$.

Let $u$ denote the solution whose data at $t_0$ are given by
this strong limit. The uniform $H^1$ bound on $u_T$ provides
a common local existence time at every point of $[t_0,T]$.
Since the limit inherits the same bound at the end of each
time step, finitely many applications of continuous dependence
give, for every $S>t_0$,
\[
 u_{T_n}\longrightarrow u\quad\text{in }C([t_0,S],H^1(\R)).
\]
In particular, the limiting solution exists globally forward
in time and inherits the uniform $H^1$ bound. To pass the higher
weighted estimates to this same solution, fix $j,m,L\ge0$
and choose $t_{j,m,L}\ge t_0$ so that
\[
 \|x^j\partial_x^m(u_{T_n}-W)(t)\|_2
 \le C_{j,m,L}a(t)^L\quad(t_{j,m,L}\le t\le T_n).
\]
For any fixed $t\ge t_{j,m,L}$ and $\varphi\in C_c^\infty(\R)$,
we may take $n$ sufficiently large that $T_n\ge t$ and use
convergence on $[t_0,t]$ to deduce
\[
 \begin{aligned}
 |(x^j\partial_x^m(u-W)(t),\varphi)|
 &=\lim_{n\to\infty}
    |((u_{T_n}-W)(t),\partial_x^m(x^j\varphi))|\\
 &\le C_{j,m,L}a(t)^L\|\varphi\|_2 .
 \end{aligned}
\]
By duality, the weighted $L^2$ bound thus passes to the limit
for every $t\ge t_{j,m,L}$ without extracting a further
subsequence. Since $L$ can be chosen arbitrarily large, we
conclude that for every $j,m$
\begin{equation}\label{p:flat}
 \|x^j\partial_x^m(u-W)\|_2=O(a^\infty)
 \quad(t\to\infty).
\end{equation}

To obtain Schwartz data at the common time $t_0$, we propagate
each finite collection of bounds back from its own starting
time. For each $m$, persistence of regularity from a sufficiently
late time gives $u\in C_{\rm loc}([t_0,\infty),H^m)$, which
provides the unweighted case of the induction. Assuming that all
lower weights are controlled at every derivative order on compact
time intervals, fix $m$ and choose $S$ large enough that
\eqref{p:flat} controls weight $j$ through order $m$ at $S$.
For the corresponding sum $Y_R^u$, defined as above with $u$
in place of $w$, the commutator requires only lower weights
through order $m+2$. Since each term of $\partial_x^{l+1}(u^5)$
again has a factor of order at most $l$ on which to place
the weight, we obtain on $[t_0,S]$, uniformly in $R$,
\[
 Y_R^u(t)\le Y_R^u(S)+C_{j,m,S}
          \int_t^S\big(1+Y_R^u(\tau)\big)\,d\tau .
\]
The bound on $Y_R^u(S)$ is independent of $R$, so Gronwall's
inequality followed by Fatou's lemma completes the induction.
Sobolev embedding applied to the resulting weighted estimates
shows that $u(t)$ is Schwartz for every $t\ge t_0$.

This regularity allows us to determine the spatial integral
of the limiting solution. Testing \eqref{p:main} against
$\chi_1(x/R)$ bounds the absolute value of the time
derivative of the truncated integral by
$C R^{-1/2}\|u_{xx}+u^5\|_2$, locally uniformly in time.
Integrating in time and letting $R\to\infty$ therefore proves
conservation of the integral, since $u(t)\in L^1$. To evaluate
it at large times, we apply Cauchy--Schwarz with weights $1$
and $x$ in \eqref{p:flat} to obtain $\|u-W\|_1=O(a^\infty)$.
As $W$ contains only odd angular modes, integration by parts
in $y$ gives $\int_{\R}W(t,x)\,dx=O(a^\infty)$, so the
conserved integral of $u$ must vanish. Conservation of mass
together with \eqref{p:apbounds} and \eqref{p:flat} likewise
gives $M(u)=\lim_{t\to\infty}M(W(t))=q_{\rm osc}$.

Translating $t_0$ to zero in both the solution and the
trajectory gives the required real, mean-zero Schwartz data.
Combining \eqref{p:flat} with \eqref{p:leadingP}, we find that
the leading term of the packet describes the solution at large
times in the sense that
\begin{equation}\label{p:leading}
 \big\|u(t,x)-2\kk\sqrt a\,Q(a(x-X))\cos(x+\phi)\big\|_{L_x^2}
 =O(a),\quad a(t)\sim(9ct)^{-\frac13}.
\end{equation}

\Needspace{9\baselineskip}
\begin{proof}[Proof of Theorem~\ref{p:fail}]
To verify the decay in $L^\infty$, we apply \eqref{p:eflat}
with $j=m=0$ and \eqref{p:flat} with $j=0$ and $m=0,1$.
Sobolev embedding and the asymptotics of $a(t)$ in
\eqref{p:leading} then give
\[
 \|u(t)\|_\infty\le \|W(t)\|_\infty+C\|u(t)-W(t)\|_{H^1}
 \lesssim a(t)^{\frac12}\lesssim t^{-\frac16}.
\]
To prove \eqref{p:lower}, we compare the Fourier mass of
$u(t)$ in shrinking neighborhoods of $\pm1$ with that of the
free Airy wave and the rescaled profiles.
For $0<\delta<1/2$, let $\Pi_\delta$ be the Fourier projection
onto $\mathcal A_\delta=\{\xi\in\R:\big||\xi|-1\big|\le\delta\}$.
With $\delta=\sqrt{a(t)}$, both rescaled frequencies
$(\xi\mp1)/a(t)$ have modulus at least $a(t)^{-1/2}$ outside
$\mathcal A_\delta$. Applying Plancherel's theorem to the two
modulated envelopes in \eqref{p:leading}, we obtain
\[
 \|(1-\Pi_\delta)u(t)\|_2^2\lesssim a(t)^2+
 \int_{\{|\eta|\ge a(t)^{-\frac12}\}}
       |\widehat Q(\eta)|^2\,d\eta\longrightarrow0.
\]

To estimate the mass of a rescaled profile in these intervals,
let $d\mu(\xi)=d\xi/|\xi|$ on $\R\setminus\{0\}$. For any fixed
$f\in L^2(\R)$, Plancherel's theorem and a change of variables give
\[
 \|\Pi_\delta T_{\lambda,z}f\|_2^2
 =\int_{\lambda\mathcal A_\delta}|\xi|\,|\widehat f(\xi)|^2\,d\mu(\xi),
 \quad
 \mu(\lambda\mathcal A_\delta)=2\log\frac{1+\delta}{1-\delta}.
\]
Since $|\xi|\,|\widehat f(\xi)|^2\in L^1(d\mu)$ and
$\mu(\lambda\mathcal A_\delta)\to0$ independently of $\lambda$,
absolute continuity of the integral gives
$\|\Pi_\delta T_{\lambda,z}f\|_2\to0$ uniformly in $\lambda>0$
and $z\in\R$.

For fixed $u_+,f_1,\ldots,f_J\in L^2(\R)$, put
$v(t)=e^{-t\partial_x^3}u_++\sum_{j=1}^J T_{\lambda_j(t),z_j(t)}f_j$.
Since the Airy group preserves the Fourier modulus, we also have
$\|\Pi_\delta e^{-t\partial_x^3}u_+\|_2=\|\Pi_\delta u_+\|_2\to0$.
Thus $\|\Pi_\delta v(t)\|_2\to0$ uniformly in the scales and
centers. Combining this with the bound
$\|v(t)\|_2\le\|u_+\|_2+\sum_{j=1}^J\|f_j\|_2$, we obtain
\[
 |(u(t),v(t))|
 \le \|u(t)\|_2\|\Pi_\delta v(t)\|_2
    +\|(1-\Pi_\delta)u(t)\|_2\|v(t)\|_2\longrightarrow0 .
\]
Expanding the square and using conservation of mass, we conclude that
\[
 \|u(t)-v(t)\|_2^2=q_{\rm osc}+\|v(t)\|_2^2+o(1),
\]
which proves \eqref{p:lower} without any separation assumption.
The uniformity in the scales and centers allows us to choose
the profiles and the Airy datum after prescribing a sequence
$t_n\to\infty$, provided they remain fixed along it. In particular,
taking $f_j=\sigma_j Q$ rules out \eqref{p:sr} along every such sequence.
\end{proof}

\endgroup

\section*{Acknowledgments}
Lei Zhang's work was partially supported by the National Key Research and Development Program of China (Grant No.~2023YFC2206100), the National Natural Science Foundation of China (Grant No.~12231008), and the Fundamental Research Funds for the Central Universities (Grant No.~2026BRSXB003).
Fan Xu's work was partially supported by the China Postdoctoral Science Foundation (Grant No.~2026M801181) and the Postdoctoral Fellowship Program of China Postdoctoral Science Foundation (Grant No.~GZC20261670).

\section*{Declaration of AI use}
OpenAI Codex was used to assist in developing and checking
parts of the mathematical arguments, particularly the construction
of the expanding wave packet in Section~\ref{p:formal} and the
backward estimate in Section~\ref{p:back}, and in editing the
manuscript. The authors take responsibility for the final content.

\end{document}